\documentclass[12pt,reqno]{amsart}

\usepackage[a4paper,margin=2.65cm]{geometry}
\usepackage{amsmath,amssymb,mathtools}
\usepackage{microtype}
\usepackage[hidelinks]{hyperref}
\usepackage{graphicx}

\numberwithin{equation}{section}
\newtheorem{theorem}{Theorem}[section]
\newtheorem{proposition}[theorem]{Proposition}
\newtheorem{lemma}[theorem]{Lemma}
\newtheorem{corollary}[theorem]{Corollary}
\theoremstyle{definition}
\newtheorem{definition}[theorem]{Definition}
\theoremstyle{remark}
\newtheorem{remark}[theorem]{Remark}

\newcommand{\R}{\mathbb R}
\newcommand{\I}{\mathcal I}
\newcommand{\G}{\mathcal G}

\newcommand{\dd}{\,\mathrm d}

\hypersetup{
	colorlinks=true,
	linkcolor=blue,        
	citecolor=red,         
	filecolor=cyan,
	urlcolor=magenta,
	linktoc=all
}

\title[Biharmonic Choquard equations with Navier data]
{Liouville theorems and solvability for Biharmonic Choquard equations with Navier boundary conditions
}

\author{Xiang Li}
\address[Xiang Li]{Department of Mathematics, Huzhou Normal University\\
	Huzhou, Zhejiang 313000, People's Republic of China}
\email{xiangli@zjnu.edu.cn}

\author{Minbo Yang}
\address[Minbo Yang]{School of Mathematical Sciences, Zhejiang Normal University\\
	Jinhua, Zhejiang 321004, People's Republic of China}
\email{mbyang@zjnu.edu.cn}

\author{Xianmei Zhou}
\address[Xianmei Zhou]{School of Mathematical Sciences, Zhejiang Normal University\\ jinhua, Jinhua Zhejiang 321004, People's Republic of China}
\email{xmzhou@zjnu.edu.cn}

\thanks{Xiang Li was supported by National Natural Science Foundation of China (Grant No. 12601193); Minbo Yang was partially supported by the National Natural Science Foundation of China (No. 12471114) and the Natural Science	Foundation of Zhejiang Province (No. LZ26A010002).}

\begin{document}

	\begin{abstract}
		We are concerned with positive classical solutions of the biharmonic
		Choquard equation
		\begin{equation*}
		\Delta^2u=\lambda\displaystyle\left(\int_{\R^N_+}
			\frac{u(y)^p}{|x-y|^\alpha}\dd y\right)u^q
		\quad\text{in }\R^N_+,
		\end{equation*}
		subject to the Navier boundary conditions
		$u=0$ and $-\Delta u=g$ on $\partial\R^N_+$.  Here $N\ge5$,
		$0<\alpha<N$, $p,q>1$, $\lambda>0$, $g\in C^2(\R^{N-1})$ is nonnegative.
		we first prove that
		every positive classical solution is superharmonic.
		For the homogeneous case  $g\equiv0$, we prove a
		Liouville-type theorem if $1<p\le p_c=\frac{2N-\alpha}{N-4}$ and $
		1<q\le p_c-1$.
		For the nonhomogeneous case with $g$ decaying like
		$(1+|x'|)^{-m}$ for some $m>0$, we obtain
		a complete characterization of the parameter
		ranges of $p,q,\alpha$, and $m$ for which positive classical solutions exist. We show that the existence of positive solutions is closely related to the decay rate of $g$ at infinity. 
		The proofs are based on a combination of Green representation formulas, the method of moving planes in integral form, and nonlinear potential estimates.

	\end{abstract}

	
	\maketitle
	
	\section{Introduction and Main results}

	In this paper, we investigate positive solutions of the following biharmonic Choquard equation with Navier boundary conditions:
	\begin{equation}\label{Pg}
		\left\{
		\begin{aligned}
			&\Delta^2u=\lambda\displaystyle\left(\int_{\R^N_+}
			\frac{u(y)^p}{|x-y|^\alpha}\dd y\right)u^q\quad&&\text{in }\R^N_+,\\
			&u=0,\quad-\Delta u=g&&\text{on }\partial\R^N_+,
		\end{aligned}
		\right.
	\end{equation}
	where $N\ge5$, $\lambda>0$, $p,q>1$, $0<\alpha<N$, and
	$g\in C^2(\R^{N-1})$ is nonnegative. Here $\R^N_+=\{(x',x_N)\in\R^{N-1}\times\R:x_N>0\}$.
	
	\begin{definition}\label{def-classical}
		A positive classical solution of \eqref{Pg} is a function
		$u\in C^4(\R^N_+)\cap C^2_{\mathrm{loc}}(\overline{\R^N_+})$ such that $u>0$ in
		$\R^N_+$, the equation and the boundary conditions hold pointwise, and
		\begin{equation}\label{potential-finite}
			\displaystyle\int_{\R^N_+}
			\frac{u(y)^p}{|x_0-y|^\alpha}\dd y<\infty\quad\text{for some  }x_{0}\in\R^N_+.
		\end{equation}
	\end{definition}
The condition~\eqref{potential-finite} is
equivalent to
\begin{equation}\label{weighted-integrability}
 \int_{\R^N_+}
 \frac{u(y)^p}{(1+|y|)^\alpha}\,\dd y<\infty.
\end{equation}
	In particular, the nonlocal term $\displaystyle\int_{\R^N_+}
			\frac{u(y)^p}{|x-y|^\alpha}\dd y$ in \eqref{Pg} is finite in $\R^N_+$ and locally
bounded on $\overline{\R^N_+}$, so  it is well defined pointwise. See Lemma~\ref{lem-weighted}.

Liouville-type theorems play an important role
	in deriving a priori estimates for nonlinear elliptic equations via blow-up arguments,
	as illustrated by the classical works of Gidas and Spruck
	\cite{GidasSpruck,GidasSpruckApriori},
	and the rescaling and doubling method developed by
	Pol\'a\v{c}ik, Quittner, and Souplet
	\cite{PolacikQuittnerSouplet}.
	Related Liouville-type results for local elliptic equations
	in the whole space, half-spaces and cones can be found in
	\cite{MitidieriPohozaev,DupaigneFarinaPetitt}.
	
	Choquard equations, which involve nonlocal convolution terms, arise naturally in mathematical physics, particularly in quantum mechanics and models of self-gravitating matter. A classical example is the Choquard--Pekar equation
	\begin{equation*}
 -\Delta u+u
 =
 \left(
 \int_{\R^3}\frac{|u(y)|^2}{|x-y|}\,\dd y
 \right)u
 \quad\text{in }\R^3.
\end{equation*}
	The variational study of this equation went back to the pioneering works of Lieb \cite{LiebChoquard} and Lions \cite{Lions}, with the Hardy--Littlewood--Sobolev inequality \cite{Lieb} are used to control the convolution term.
	Over the past years, various results have been established for
	Choquard equations and related inequalities in the whole space
	\cite{MorozVanSchaftingen, MorozVanSchaftingenGroundstates,WangZhou},
	exterior domains \cite{MorozVanSchaftingenExterior},
	punctured domains \cite{ChenZhouSingularities},
	and cone-like domains \cite{GherguYuCones}.

	In the half-space,  
	Luo and Xu \cite{LuoXu} considered the homogeneous Choquard
	problem with a Dirichlet boundary condition
	\begin{equation*}
		\begin{cases}
			-\Delta u
			=\displaystyle\left(\int_{\R^N_+}
			\frac{u(y)^p}{|x-y|^\alpha}\dd y\right)u^q
			&\text{in }\R^N_+,\quad N\ge3,\\
			u=0 &\text{on }\partial\R^N_+.
		\end{cases}
	\end{equation*}
	Using the method of moving planes, they established the
	nonexistence of nontrivial nonnegative classical solutions
	provided that
	\begin{equation*}
	1<p\le\frac{2N-\alpha}{N-2},
	\quad
	1\le q\le\frac{N+2-\alpha}{N-2}
	\le\frac{N}{N-2}.
	\end{equation*}
	Related results concerning isolated boundary singularities
	of second-order Choquard equations in the half-space
	were obtained by Wang and Hajaiej \cite{WangHajaiej}.
	More recently, Ghergu \cite{Ghergu2026} investigated the
	Robin boundary value problem
	\begin{equation*}
		\begin{cases}
			-\Delta u
			=\displaystyle\lambda\left(\int_{\R^N_+}
			\frac{u(y)^p}{|x-y|^\alpha}\dd y\right)u^q
			&\text{in }\R^N_+, \\
			\displaystyle\beta u+\partial_\nu u=g
			&\text{on }\partial\R^N_+,
		\end{cases}
	\end{equation*}
	where $N\ge2$, $p,q,\lambda>0$, $0<\alpha<N$,
	$\beta\in\R$, and
	$0\le g\in C_{\mathrm{loc}}^{1,\gamma}(\R^{N-1})$.
	He proved nonexistence results for $\beta<0$
	and established existence criteria for $\beta\ge0$
	with a power-like boundary condition, depending on the
	decay rate of $g$. Recently, Tang and Xu \cite{XuTang} considered the harmonic equation with Hartree type Neumann boundary condition in the upper half space.
	
	For fourth-order elliptic equations, various classification
	results, Liouville-type theorems, and a priori estimates
	have been established in the whole space, exterior domains,
	and half-spaces; see, for example,
	\cite{Lin,GuoLiu,FangChen,ReichelWeth}.
	Unlike the Laplacian, the biharmonic operator has no maximum principle on a general domain, and
	its positivity properties depend on the geometry of the
	domain and the boundary conditions
	\cite{Boggio,GazzolaGrunauSweers}.
	Thus, a key step in the analysis of  biharmonic questions is to prove the superharmonic property $-\Delta u>0$.
	
	For the homogeneous Navier problem in the half-space
	\begin{equation}\label{NH}
		\begin{cases}
			\Delta^2u=u^p &\text{in }\R^N_+,\\
			u=\Delta u=0 &\text{on }\partial\R^N_+,
		\end{cases}
		\quad p>1,\quad N>4,
	\end{equation}
	Chen, Fang, and Li \cite{ChenFangLi} proved that every
	positive solution to \eqref{NH} satisfies
	\begin{equation*}
	-\Delta u>0\quad\text{in }\R^N_+,
	\end{equation*}
	and  also  established a Liouville-type theorem for \eqref{NH}. For further Liouville-type results concerning Navier problems
	and related integral equations and systems in the half-space,
	we refer to \cite{CaoChen,CaoDai,CaoDaiSystem,ZhuoLi}
	and the references therein.
	
	For nonlocal equations, Wang and Zhou \cite{WangZhou} studied the  biharmonic Choquard equation in the whole space
	\begin{equation}\label{c1}
		\Delta^2u
		=
		\left(
		\int_{\R^N}\frac{u(y)^p}{|x-y|^\alpha}\dd y
		\right)u^q
		\quad\text{in }\R^N,\quad N>4,
	\end{equation}
	where $p,q>0$, $0<\alpha<N$.
	They showed that every nontrivial
	nonnegative classical solution for \eqref{c1} is superharmonic:
	\begin{equation*}
	-\Delta u>0\quad\text{in }\R^N.
	\end{equation*}
	Using bootstrap estimates and the method of scaling spheres, they
	proved that no nontrivial nonnegative classical solution exists for \eqref{c1}  when
	\begin{equation*}
		1\le p\le\frac{2N-\alpha}{N-4},
		\quad
		0<q\le\frac{N+4-\alpha}{N-4},
		\quad
		p+q<\frac{3N+4-2\alpha}{N-4}.
	\end{equation*}
	Ghergu, Miyamotoa and Moroz \cite{GherguMiyamotoMoroz} obtained the Liouville-type results for supersolutions to \eqref{c1}.  In an exterior domain, Zhou \cite{Zhou2025} studied biharmonic Choquard inequalities with Hardy potentials, imposing $-\Delta u>0$ in the definition of a positive supersolution. 
	
	To the best of our knowledge, the existence and nonexistence of positive classical solutions to the biharmonic Choquard problem \eqref{Pg} with Navier boundary conditions in a half-space have not yet been fully understood. This naturally leads to the following two questions:
	\par\noindent\textup{(i)} When $g\equiv0$, for which pairs $(p,q)$ does
	problem \eqref{Pg} admit no positive classical solution?
	\par\noindent\textup{(ii)} When $g\not\equiv0$, how does the decay of
	$g(x')$, $x'\in\R^{N-1}$, affect the existence of a solution to problem \eqref{Pg}?
	
	In the present half-space problem, we first prove that every positive
	classical solution of \eqref{Pg} satisfies
	\begin{equation}\label{sph}
		-\Delta u>0\quad\text{in }\R^N_+.
	\end{equation}
	Let $v=-\Delta u$.  Then equation \ref{Pg} reduces to
	\begin{equation*}
		\left\lbrace 
		\begin{aligned}
			-\Delta v&=\lambda\displaystyle\left(\int_{\R^N_+}
			\frac{u(y)^p}{|x-y|^\alpha}\dd y\right)u^q,\ \
			&&\mbox{in }\R^N_+,\\
			v&=g,\ \
			&&\mbox{on }\partial\R^N_+.
		\end{aligned}
		\right.
	\end{equation*}
	However, we cannot directly get $v>0$ by a application of the maximum principle.     
	To overcome this difficulty, we establish
	the exact representation
	\begin{equation}\label{representation00}
		-\Delta u
		=
		P[g]+\lambda G_2\left[\left(\int_{\R^N_+}
			\frac{u(y)^p}{|x-y|^\alpha}\dd y\right)u^q\right]>0
		\quad\text{in }\R^N_+,
	\end{equation}
	where $P$ and $G_2$ denote the half-space Poisson and Dirichlet Green
	operators.
	Thus, for any nonnegative \(C^2\) boundary data \(g\), every positive classical solution to \eqref{Pg} satisfies the
	superharmonic property \eqref{sph}, without any prescribed behavior
	of $u$ or $\Delta u$ at infinity.
	
	Throughout the paper, $g\in C^2(\R^{N-1})$ is nonnegative.
	Define
	\begin{equation*}
	p_c=\frac{2N-\alpha}{N-4},
	\quad q_c=\frac{N+4-\alpha}{N-4}=p_c-1.
	\end{equation*}
	Our first main results are the following Liouville theorems for the
	homogeneous problem \eqref{Pg}.
	
	\begin{theorem}\label{thm-homogeneous}
		Suppose that  $g\equiv0$ and $0<\alpha<\min\{8,N\}$. If
		\begin{equation}\label{condition-homogeneous}
			1<p\le p_c,\quad
			1<q\le q_c,
		\end{equation}
		then \eqref{Pg} has no positive classical solution for any $\lambda>0$.
	\end{theorem}
	The proof of Theorem~\ref{thm-homogeneous} is divided into two
cases. For $(p,q)\neq(p_c,q_c)$, we use the method of moving
planes in integral form developed by Chen, Li, and Ou \cite{ChenLiOu} and a concavity argument. At $(p,q)=(p_c,q_c)$, we first exclude finite-energy solutions to \eqref{Pg} 
by an integral identity, and then use the Kelvin transform and
the moving-plane method to extend the result to all positive
classical solutions to \eqref{Pg}.

	We next consider the problem with nonhomogeneous Navier
	boundary conditions. In contrast to the homogeneous case,
	the representation formula \eqref{representation00} yields
	\begin{equation*}
	-\Delta u\ge P[g]>0
	\quad\text{in }\R^N_+,
	\end{equation*}
	provided that $g\ge0$ and $g\not\equiv0$.
	To understand how the decay rate of $g$ 
	affects the existence of positive solutions to \eqref{Pg}, we assume that
	\begin{equation}\label{g-two-sided}
		c_0(1+|x'|)^{-m}\le g(x')\le
		c_1(1+|x'|)^{-m},
		\quad x'\in\R^{N-1},
	\end{equation}
	for some $m>0$ and constants $c_0,c_1>0$.
	
Assume that $g$ satisfies \eqref{g-two-sided}
with $m>1$. By the Green representation formula
and the asymptotic estimates for the linear
Navier extension $B_g$ established in Section \ref{sharp estimates},
every positive classical solution of \eqref{Pg}
satisfies
\begin{equation*}
	u(x)\geq C 
	\begin{cases}
		|x|^{2-m}, & 1<m<N-1,\\[2mm]
		|x|^{3-N}\log|x|, & m=N-1,\\[2mm]
		|x|^{3-N}, & m>N-1,
	\end{cases}
	\quad\text{as }|x|\to\infty
\end{equation*}
in every fixed non-tangential cone. The following theorem establishes a necessary and sufficient condition for the existence of positive solutions in terms of $m$, $p$, and $q$.
	
	\begin{theorem}
		\label{thm-forced}
	Let $p,q>1$, $0<\alpha<N$ and suppose that $g$ satisfies \eqref{g-two-sided}. Then problem
		\eqref{Pg} has a positive classical solution for some $\lambda>0$ if
		and only if one of the following alternatives holds:
		\begin{enumerate}
			\item $2<m<N-1$ and
			\begin{equation}\label{condition-forced-regular}
				\left\{
				\begin{aligned}
					&p>\frac{N-\alpha}{m-2},\\
					&q\ge 1+\frac{4-\alpha}{m-2},\\
					&p+q\ge 1+\frac{N+4-\alpha}{m-2},\\
					&(p,q)\ne
					\left(
					\frac{N}{m-2},
					1+\frac{4-\alpha}{m-2}
					\right);
				\end{aligned}
				\right.
			\end{equation}
			
			\item $m\ge N-1$ and
			\begin{equation}\label{condition-forced-saturated}
				\left\{
				\begin{aligned}
					&p>\frac{N-\alpha}{N-3},\\
					&q>1+\frac{4-\alpha}{N-3},\\
					&p+q>1+\frac{N+4-\alpha}{N-3}.
				\end{aligned}
				\right.
			\end{equation}
		\end{enumerate}
	\end{theorem}
The admissible regions in the $(p, q)$-plane are illustrated in Appendix \ref{app}.


\begin{remark}
		Indeed, as shown in
		Theorem~\ref{thm-forced-existence}, if either case (1) or case (2) in Theorem~\ref{thm-forced} holds, then there exists
		$
			\lambda_0=\lambda_0(N,\alpha,p,q,g)>0
		$
		such that \eqref{Pg} has a positive classical solution for every
		$0<\lambda\le\lambda_0$.  
	\end{remark}

	\begin{remark}
		When $m=N-2$, every positive classical solution to \eqref{Pg} satisfies
		\begin{equation*}
		u(x)\geq C  |x|^{4-N}
		\quad\text{as }|x|\to\infty
		\end{equation*}
		in every fixed non-tangential cone. In this case, the strict inequalities
		in \eqref{condition-forced-regular} coincide with those obtained by
		Zhou \cite{Zhou2025} for Choquard supersolutions
		in exterior domains.
	\end{remark}

	The rest of the paper is organized as follows.  Section \ref{sect2} establishes
	the exact Green representation and strict superharmonicity.  Section \ref{sect3}
	proves the homogeneous Liouville theorems.  Section \ref{sharp estimates} derives the sharp
	estimates for the linear boundary potential, the Riesz potential, and
	the Navier Green operator.  Sections \ref{sect5} and \ref{sect6} prove the nonexistence and
	existence results of Theorem~\ref{thm-forced}, respectively.
	
	 Throughout the paper, for convenience in the proof, we set 
	\begin{equation*}
	\I_\alpha(u^{p})(x):=\int_{\R^N_+}\frac{u(y)^{p}}{|x-y|^\alpha}\dd y
	\quad\text{for all }x\in\R^N_+.
	\end{equation*}
	Moreover, $C$ and $c$ denote positive constants whose values may change from line to line.

\section{Green representation and superharmonicity}\label{sect2}
In this section, we establish the integral representation of positive classical solutions to \eqref{Pg} and derive their strict superharmonicity property. We first recall the relevant Green and Poisson kernels in the half-space and establish some preliminary properties of the Riesz potential.

\subsection{Green kernels for the Laplacian and biharmonic operator}

We recall the Green kernels associated with the Laplacian
and the biharmonic operator in the half-space $\R^N_+$.

For $N\ge 3$, the Dirichlet Green kernel of $-\Delta$ in
$\R^N_+$ is given by
\begin{equation*}
G_2(x,y)=\Phi_N(x-y)-\Phi_N(x-y^*),
\end{equation*}
where $x,y\in\R^N_+$, $y^*=(y',-y_N)$ denotes the reflection
of $y$ across $\partial\R^N_+$, and
\begin{equation*}
\Phi_N(z)=\frac{|z|^{2-N}}{(N-2)\omega_{N-1}},
\quad
\omega_{N-1}=|\mathbb S^{N-1}|.
\end{equation*}
In particular,
\begin{equation*}
-\Delta_xG_2(x,y)=\delta_y
\quad\text{in }\R^N_+,
\quad
G_2(x,y)=0
\quad\text{on }\partial\R^N_+.
\end{equation*}

For $N\ge 5$, the Navier Green kernel of $\Delta^2$
in $\R^N_+$ admits the explicit representation
\begin{equation}\label{GN}
G_N(x,y)=\Psi_N(x-y)-\Psi_N(x-y^*),
\end{equation}
where
\begin{equation*}
\Psi_N(z)=
\frac{|z|^{4-N}}
{2(N-4)(N-2)\omega_{N-1}}.
\end{equation*}
It satisfies
\begin{equation*}
\Delta_x^2G_N(x,y)=\delta_y
\quad\text{in }\R^N_+,
\end{equation*}
together with the Navier boundary conditions
\begin{equation*}
G_N(x,y)=\Delta_xG_N(x,y)=0
\quad\text{on }\partial\R^N_+.
\end{equation*}
Moreover, the two Green kernels are related by
\begin{equation}\label{GN-G2}
-\Delta_xG_N(x,y)=G_2(x,y),
\quad
 x,y\in\R^N_+,\quad x\ne y.
\end{equation}
The Navier Green kernel also satisfies the  estimate
\begin{equation}\label{GN-estimate}
G_N(x,y)\simeq
|x-y|^{4-N}
\min\left\{
1,\frac{x_Ny_N}{|x-y|^2}
\right\},
\quad x,y\in\R^N_+.
\end{equation}

We next recall the Poisson kernel for the half-space $\R^N_+$,
denoted by
\begin{equation*}
P(x,z)=c_N\frac{x_N}
{(|x'-z|^2+x_N^2)^{N/2}},
\quad x\in\R^N_+,\quad z\in\R^{N-1}.
\end{equation*}
For nonnegative functions $f$ on $\R^{N-1}$ and $h$ on
$\R^N_+$, we define the corresponding Poisson and Navier
Green potentials by
\begin{equation*}
P[f](x)=\int_{\R^{N-1}}P(x,z)f(z)\,\dd z,
\quad
G[h](x)=\int_{\R^N_+}G_N(x,y)h(y)\,\dd y,
\end{equation*}
whenever the integrals are finite.

For $m>1$, we introduce the linear biharmonic boundary
potential associated with $g$ by
\begin{equation}\label{Bg-def}
B_g(x)=b_Nx_N\int_{\R^{N-1}}
\frac{g(z)}
{(|x'-z|^2+x_N^2)^{(N-2)/2}}\,\dd z.
\end{equation}
Equivalently, taking the Fourier transform in the
tangential variables $x'$, we obtain
\begin{equation*}
\widehat{B_g}(\xi,x_N)
=\frac{x_N}{2|\xi|}
e^{-x_N|\xi|}\widehat g(\xi).
\end{equation*}
Moreover, $B_g$ satisfies
\begin{equation*}
\begin{cases}
\Delta^2B_g=0
& \text{in }\R^N_+,\\
B_g=0,\quad -\Delta B_g=g
& \text{on }\partial\R^N_+,
\end{cases}
\end{equation*}
and 
\begin{equation}\label{Bg-Pg}
-\Delta B_g=P[g]
\quad\text{in }\R^N_+.
\end{equation}

We next establish a weighted integrability criterion for the Riesz potential $\I_\alpha(u^p)$, which also ensures its local boundedness.
\begin{lemma}\label{lem-weighted}
Let $u$ be a nonnegative, locally bounded function on
$\overline{\R^N_+}$ and assume that $0<\alpha<N$ and $p>0$. Then \eqref{potential-finite} holds if and only if \eqref{weighted-integrability} holds. Moreover, under either condition, 
 $\I_\alpha(u^p)$ is finite in
$\R^N_+$ and locally bounded on $\overline{\R^N_+}$.
\end{lemma}

\begin{proof}
Suppose first that \eqref{potential-finite} holds. Since
$
|x^0-y|\le C(1+|y|)$ for  $y\in\R^N_+$,
we have
\begin{equation*}
\int_{\R^N_+}
\frac{u(y)^p}{(1+|y|)^\alpha}\,\dd y
\le C\int_{\R^N_+}
\frac{u(y)^p}{|x^0-y|^\alpha}\,\dd y
<\infty.
\end{equation*}
Thus \eqref{weighted-integrability} holds.

Conversely, assume that \eqref{weighted-integrability}
holds. Let $K\subset\overline{\R^N_+}$ be compact and
 choose $R>2$ such that $K\subset B_{R/2}$.
We split
\begin{equation*}
\I_\alpha(u^p)(x)
=
\int_{B_R\cap\R^N_+}
\frac{u(y)^p}{|x-y|^\alpha}\,\dd y
+
\int_{\R^N_+\setminus B_R}
\frac{u(y)^p}{|x-y|^\alpha}\,\dd y.
\end{equation*}
Since $u$ is locally bounded, we have 
\begin{equation*}
\sup_{x\in K}
\int_{B_R\cap\R^N_+}
\frac{u(y)^p}{|x-y|^\alpha}\,\dd y
\le C_{R}\int_{B_{2R}}|z|^{-\alpha}\,\dd z
<\infty.
\end{equation*}
On the other hand, for $x\in K$ and $|y|\ge R$,
we have
$
|x-y|\ge c(1+|y|),
$
where $c>0$ is independent of $x$ and $y$. Hence
\begin{equation*}
\sup_{x\in K}
\int_{\R^N_+\setminus B_R}
\frac{u(y)^p}{|x-y|^\alpha}\,\dd y
\le C
\int_{\R^N_+}
\frac{u(y)^p}{(1+|y|)^\alpha}\,\dd y
<\infty.
\end{equation*}
Combining these estimates, we  yield
\begin{equation*}
\sup_{x\in K}\I_\alpha(u^p)(x)<\infty.
\end{equation*}
Since $K$ is arbitrary, the proof is complete.
\end{proof}

\subsection{Integral representations}
Under the Navier boundary conditions, letting $v=-\Delta u$ and $F=\I_\alpha(u^p)u^q$, 
we rewrite the fourth-order problem \eqref{Pg}
as the cooperative system
\begin{equation}\label{uv}
\begin{cases}
-\Delta u=v
& \text{in }\R^N_+,\\
-\Delta v=\lambda F
& \text{in }\R^N_+,\\
u=0,\quad v=g
& \text{on }\partial\R^N_+.
\end{cases}
\end{equation}

If $u\in C^4(\R^N_+)\cap C^2_{\mathrm{loc}}(\overline{\R^N_+})$, then $v\in C^2(\R^N_+)\cap C_{\mathrm{loc}}(\overline{\R^N_+})$.  
By Lemma~\ref{lem-weighted}, $F$ is positive and locally bounded
on $\overline{\R^N_+}$. We first deduce the following local boundary regularity for \eqref{uv}.
\begin{lemma}
\label{lem-boundary-regularity}
Let $u$ be a positive classical solution of \eqref{Pg}, and set
\[
v=-\Delta u.
\]
Then, for every $1<r<\infty$,
\[
v\in W_{\mathrm{loc}}^{2,r}
\bigl(\overline{\R^N_+}\bigr).
\]
Consequently, for every $0<\gamma<1$,
\[
v\in C_{\mathrm{loc}}^{1,\gamma}
\bigl(\overline{\R^N_+}\bigr),
\quad
u\in C_{\mathrm{loc}}^{3,\gamma}
\bigl(\overline{\R^N_+}\bigr).
\]
In particular, the normal derivatives
$\partial_\nu v$ and $\partial_\nu\Delta u=-\partial_\nu v$
are well defined and locally continuous on
$\partial\R^N_+$.
\end{lemma}

\begin{proof}
We easily see that  $v$ is continuous on
$\overline{\R^N_+}$ and satisfies \eqref{uv}.
For fixed   $z\in\partial\R^N_+$ and 
$R>0$, applying the local boundary $W^{2,r}$ estimate to \eqref{uv}, we have  
\[
\|v\|_{W^{2,r}(B_R^+(z))}
\leq
C\left(
\|v\|_{L^r(B_{2R}^+(z))}
+\lambda\|F\|_{L^r(B_{2R}^+(z))}
+\|g\|_{W^{2-1/r,r}(B_{2R}'(z))}
\right),
\]
where
\[
B_R^+(z)=B_R(z)\cap\R^N_+,
\quad
B_R'(z)=B_R(z)\cap\partial\R^N_+.
\]
Hence
$
v\in W_{\mathrm{loc}}^{2,r}
\bigl(\overline{\R^N_+}\bigr)$ for every
$ 1<r<\infty.
$
Taking $r>N$ and using the Sobolev embedding theorem, we obtain
$
v\in C_{\mathrm{loc}}^{1,\gamma}
\bigl(\overline{\R^N_+}\bigr)$ with 
$
\gamma=1-\frac Nr.
$
Finally, together with 
the local boundary Schauder estimates, it follows by \eqref{uv} that 
$
u\in C_{\mathrm{loc}}^{3,\gamma}
\bigl(\overline{\R^N_+}\bigr)$ for every $
0<\gamma<1$.
\end{proof}

For \eqref{uv} on bounded domains, applying the maximum principle, we yield $v>0$, provided
its boundary values are nonnegative and the right-hand
side is nontrivial. In the half-space $\R^N_+$, however, this
argument cannot be applied directly, since the behavior
of $v$ at infinity is not controlled. Indeed, the boundary condition $v=g\ge0$ on  $\partial\R^N_+$
does not guarantee the nonnegativity of $v$ in
$\R^N_+$ without additional control at infinity.

To overcome this difficulty, we will consider the bounded half-ball
\begin{equation*}
B_R^+=B_R(0)\cap\R^N_+.
\end{equation*}
Applying Green's identity on $B_R^+$,  we obtain two  boundary terms: the flat boundary $\partial\R^N_+\cap B_R$ and the
hemispherical boundary $\partial B_R\cap\R^N_+$.
The former boundary can be handled using the prescribed Navier boundary
conditions, whereas the latter boundary requires additional estimates
due to the lack of control at infinity.
By carefully estimating these terms and letting $R\to\infty$,
we obtain an exact Green representation for positive solutions to \eqref{Pg},
which implies the superharmonic property
$-\Delta u>0$ in $\R^N_+$.

\begin{proposition}\label{prop-representation}
Let $u$ be a positive classical solution of \eqref{Pg}. Let $g\in C^{2}(\R^{N-1})$ be a non-negative function. Then the following assertions hold.

\begin{enumerate}
\item[(i)] If $g\equiv0$, then
\begin{equation}\label{rep-homogeneous}
u(x)=\lambda\int_{\R^N_+}G_N(x,y)
\I_\alpha(u^p)(y)u(y)^q\,\dd y.
\end{equation}

\item[(ii)] If $g$ satisfies \eqref{g-two-sided},
then necessarily $m>1$, and
\begin{equation}\label{rep-forced}
u(x)=B_g(x)+\lambda\int_{\R^N_+}G_N(x,y)
\I_\alpha(u^p)(y)u(y)^q\,\dd y.
\end{equation}
\end{enumerate}

In either case,
\begin{equation}\label{v-representation}
-\Delta u(x)
=P[g](x)+\lambda\int_{\R^N_+}G_2(x,y)
\I_\alpha(u^p)(y)u(y)^q\,\dd y>0,
\end{equation}
where $P[0]=0$.
\end{proposition}

\begin{proof}

 We divide the proof into three steps. Set
\[
F=\I_\alpha(u^p)u^q.
\]
By Lemma~\ref{lem-weighted}, $F$ is positive and locally bounded
on $\overline{\R^N_+}$.

\medskip
\noindent\textbf{Step 1.}
Fix $x\in\R^N_+$ and $R>4|x|$. Choose a nonincreasing function
$\vartheta\in C^\infty([0,\infty))$ such that
\[
0\leq\vartheta\leq1,\quad
\vartheta=1\ \text{on }[0,1],\quad
\vartheta=0\ \text{on }[2,\infty),
\]
and define
\[
\chi_R(y)=\vartheta\left(\frac{|y|}{R}\right).
\]
Then
\begin{equation*}
|\nabla^j\chi_R|\le C_jR^{-j},
\quad 1\le j\le4,
\end{equation*}
and by the radiality of $\chi_R$, we have  
\begin{equation*}
\partial_{y_N}\chi_R=0
\quad\text{on }\partial\R^N_+.
\end{equation*}

Let $\varepsilon>0$ sufficiently small and 
\begin{equation*}
\Omega_{R,\varepsilon}
=
(B_{2R}\cap\R^N_+)\setminus\overline{B_\varepsilon(x)},
\quad
\phi_R(y)=\chi_R(y)G_N(x,y).
\end{equation*}
Applying Green's identity on $\Omega_{R,\varepsilon}$, we obtain
\begin{equation}\label{e1}
\begin{aligned}
&\int_{\Omega_{R,\varepsilon}}
\bigl(u\Delta^2\phi_R-\phi_R\Delta^2u\bigr)\,\dd y\\
&\quad=
\int_{\partial\Omega_{R,\varepsilon}}
\bigl(
u\partial_\nu\Delta\phi_R
-(\partial_\nu u)\Delta\phi_R
+(\Delta u)\partial_\nu\phi_R
-\phi_R\partial_\nu\Delta u
\bigr)\,\dd S_y.
\end{aligned}
\end{equation}
By Lemma~\ref{lem-boundary-regularity},
 all boundary traces appearing in \eqref{e1}  are well defined.

We first consider the left sdie  integration in \eqref{e1}. Define 
\begin{equation*}
\mathcal C_R(x,y)
:=
\Delta_y^2\bigl(\chi_R(y)G_N(x,y)\bigr)
-\chi_R(y)\Delta_y^2G_N(x,y).
\end{equation*}
Since $x\notin\Omega_{R,\varepsilon}$,
$
\Delta_y^2G_N(x,y)=0$ in 
$\Omega_{R,\varepsilon}.
$
Furthermore, $\mathcal C_R$ is supported in
\begin{equation*}
A_R=\{y\in\R^N_+:R<|y|<2R\}.
\end{equation*}
Consequently, for $\varepsilon$ small enough, we have 
\begin{equation*}
\int_{\Omega_{R,\varepsilon}}
u\Delta^2\phi_R\,\dd y
=
\int_{A_R}u(y)\mathcal C_R(x,y)\,\dd y.
\end{equation*}
Using \eqref{Pg} and the local boundedness
of $F$,  we obtain
\begin{align*}
&\lim_{\varepsilon\rightarrow0}
\int_{\Omega_{R,\varepsilon}}
\bigl(u\Delta^2\phi_R-\phi_R\Delta^2u\bigr)\,\dd y\\
&\quad=
\int_{A_R}u(y)\mathcal C_R(x,y)\,\dd y
-\lambda\int_{\R^N_+}
\chi_R(y)G_N(x,y)F(y)\,\dd y,
\end{align*}
where we have used the local integrability of
$G_N(x,y)\simeq|x-y|^{4-N}$ near $y=x$.

We next consider the boundary terms in \eqref{e1}. The boundary integral over $\partial B_{2R}\cap\R^N_+$ vanishes, since $\phi_R$ and its derivatives vanish there.
On the flat boundary $\partial\R^N_+\cap B_{2R}$, 
notice that 
\begin{equation*}
	u=G_N(x,\cdot)=\Delta_yG_N(x,\cdot)
	=-G_2(x,\cdot)=0
	\quad\text{on }\partial\R^N_+,
\end{equation*}
and 
\begin{equation*}
\Delta\phi_R
=
\chi_R\Delta_yG_N
+2\nabla\chi_R\cdot\nabla_yG_N
+G_N\Delta\chi_R,
\end{equation*}
then we have
\[
\phi_R=\Delta\phi_R=0
\quad\text{on }\partial\R^N_+.
\]
Thus, 
the term involving $\Delta u=-g$ remains.
Using the explicit normal derivative of $G_N$, we obtain
\begin{equation*}
\begin{aligned}
\int_{\partial\R^N_+}
(\Delta u)\partial_\nu\phi_R\,\dd y'
&=
b_Nx_N\int_{\R^{N-1}}
\frac{\chi_R(z,0)g(z)}
{\bigl(|x'-z|^2+x_N^2\bigr)^{(N-2)/2}}
\,\dd z
=:B_{g,R}(x).
\end{aligned}
\end{equation*}

On the inner boundary
$\partial B_\varepsilon(x)$, there exists $C_x>0$ such that
\[
|\partial_\nu u|
+|\Delta u|
+|\partial_\nu\Delta u|
\leq C_x
\quad\text{on }\partial B_\varepsilon(x)
\]
for all sufficiently small $\varepsilon>0$.
Since $\chi_R=1$ near $x$, we have
$\phi_R=G_N(x,\cdot)$ on this sphere.
Using the local expansions
\begin{equation*}
G_N(x,y)=\Psi_N(x-y)+O(1),
\quad
\Delta_yG_N(x,y)=-\Phi_N(x-y)+O(1),
\end{equation*}
as $y\to x$, 
for $y\in\partial B_\varepsilon(x)$, we deduce that 
\[
|\Delta_y\phi_R(y)|
\leq C_x\varepsilon^{2-N},
\quad
|\partial_\nu\phi_R(y)|
\leq C_x\varepsilon^{3-N},
\quad
|\phi_R(y)|
\leq C_x\varepsilon^{4-N},
\]
from which we conclude that 
\begin{align*}
\left|
\int_{\partial B_\varepsilon(x)}
(\partial_\nu u)\Delta\phi_R\,\dd S_y
\right|
&\leq C_x\varepsilon,\\
\left|
\int_{\partial B_\varepsilon(x)}
(\Delta u)\partial_\nu\phi_R\,\dd S_y
\right|
&\leq C_x\varepsilon^2,\\
\left|
\int_{\partial B_\varepsilon(x)}
\phi_R\partial_\nu\Delta u\,\dd S_y
\right|
&\leq C_x\varepsilon^3.
\end{align*}
Therefore,
it follows that 
\begin{equation*}
\lim_{\varepsilon\rightarrow0}
\int_{\partial B_\varepsilon(x)}
u\partial_\nu\Delta\phi_R\,\dd S_y
=-u(x),
\end{equation*}
and hence the boundary integral in \eqref{e1} converges to
$B_{g,R}(x)-u(x)$  as $\varepsilon\rightarrow0$.
Consequently,
we have 
\begin{equation}\label{key1}
\begin{aligned}
u(x)
={}&B_{g,R}(x)
+\lambda\int_{\R^N_+}
\chi_R(y)G_N(x,y)F(y)\,\dd y
-\int_{A_R}u(y)\mathcal C_R(x,y)\,\dd y.
\end{aligned}
\end{equation}
\medskip
\noindent\textbf{Step 2.}
For fixed $x\in\R^N_+$, $R>4|x|$, and $y\in A_R$, by \eqref{GN} and the mean-value theorem,
there holds 
\begin{equation*}
|\nabla_y^kG_N(x,y)|
\le C_x|y|^{3-N-k},
\quad 0\le k\le4,
\end{equation*}
which  implies
\begin{equation}\label{remainder-kernel}
|\mathcal C_R(x,y)|\le C_xR^{-N-1},
\quad y\in A_R.
\end{equation}
By \eqref{weighted-integrability}, Lemma~\ref{lem-weighted} and H\"older's inequality, we have 
\begin{equation*}
\begin{aligned}
\int_{A_R}u(y)\,\dd y
&\le
\left(
\int_{A_R}
\frac{u(y)^p}{(1+|y|)^\alpha}\,\dd y
\right)^{1/p}
\left(
\int_{A_R}
(1+|y|)^{\alpha/(p-1)}\,\dd y
\right)^{1-1/p}
\le
CR^{N(1-1/p)+\alpha/p}.
\end{aligned}
\end{equation*}
Consequently, by \eqref{remainder-kernel}, we deduce that 
\begin{equation*}
\begin{aligned}
\left|
\int_{A_R}u(y)\mathcal C_R(x,y)\,\dd y
\right|
&\le
CR^{-1-(N-\alpha)/p}
\rightarrow0
\quad\text{as }R\to\infty.
\end{aligned}
\end{equation*}

Suppose that $g$ satisfies \eqref{g-two-sided}.
We  show that $m>1$.
Indeed, if $m\le1$, by the lower bound for $g$, we have  
\begin{equation*}
B_{g,R}(x)
\ge c\int_1^R r^{-m}\,\dd r
\rightarrow\infty
\end{equation*}
for every fixed $x\in\R^N_+$, which  contradicts the finiteness of $u(x)$.
Thus $m>1$.

For $m>1$, since  $B_g$ is finite, using the monotone convergence theorem and taking $R\rightarrow+\infty$ in \eqref{key1}, we prove  
\eqref{rep-forced}. When $g\equiv0$, the boundary
term vanishes, and the same argument gives
\eqref{rep-homogeneous}.

\medskip
\noindent\textbf{Step 3.}
We first derive the representation of $-\Delta u$ in the
distributional sense.  
\eqref{rep-homogeneous} and
\eqref{rep-forced}  can be written
uniformly as
\begin{equation*}
	u(x)
	=
	B_g(x)
	+\lambda\int_{\R^N_+}G_N(x,y)F(y)\,\dd y,
\end{equation*}
where $B_g\equiv0$ when $g\equiv0$. Let
$\varphi\in C_c^\infty(\R^N_+)$, we have 
\begin{align*}
	\int_{\R^N_+}
	|\Delta\varphi(x)|
	\left(
	\int_{\R^N_+}G_N(x,y)F(y)\,\dd y
	\right)\dd x
	&=
	\frac{1}{\lambda}
	\int_{\R^N_+}
	|\Delta\varphi(x)|
	\bigl(u(x)-B_g(x)\bigr)\,\dd x\\
	&\le
	\frac{1}{\lambda}
	\int_{\operatorname{supp}\varphi}
	|\Delta\varphi(x)|u(x)\,\dd x
	<\infty.
\end{align*}
Therefore, by Fubini's theorem and \eqref{GN-G2}, we  yield
\begin{align*}
	\langle-\Delta u,\varphi\rangle
	={}&
	\int_{\R^N_+}B_g(x)(-\Delta\varphi(x))\,\dd x
	+
	\lambda\int_{\R^N_+}F(y)
	\left(
	\int_{\R^N_+}
	G_N(x,y)(-\Delta\varphi(x))\,\dd x
	\right)\dd y\\
	={}&
	\int_{\R^N_+}P[g](x)\varphi(x)\,\dd x
	+
	\lambda\int_{\R^N_+}F(y)
	\left(
	\int_{\R^N_+}G_2(x,y)\varphi(x)\,\dd x
	\right)\dd y,
\end{align*}
which implies \eqref{v-representation} holds
in the sense of distributions.

We next prove that the function
\begin{equation}\label{e2}
	x\mapsto
\int_{\R^N_+}G_2(x,y)F(y)\,\dd y
\end{equation}
is finite and continuous in $\R^N_+$.
Let $K$ be a compact set of $\R^N_+$. Then
\begin{equation*}
	\int_{B_{R}}G_{2}(x,y)F(y) \,\dd y\leq C\int_{B_{R}}|x-y|^{2-N}dy<\infty,
\end{equation*}
for $R>0$ and  $x\in K$.
Fix $x^0\in\R^N_+$.
There exists
$R_0>0$ such that
\begin{equation*}
\sup_{x\in K}G_2(x,y)
\le C_{K,x^0}G_N(x^0,y),
\quad |y|\ge R_0.
\end{equation*}
Consequently, we have
\begin{align*}
\sup_{x\in K}
\int_{\{|y|\ge R_0\}}G_2(x,y)F(y)\,\dd y
&\le
C_{K,x^0}
\int_{\R^N_+}G_N(x^0,y)F(y)\,\dd y
\\
&\le
\frac{C_{K,x^0}}{\lambda}u(x^0)
<\infty.
\end{align*}
By the preceding estimate and the dominated convergence theorem, we know that the map \eqref{e2}
is continuous in $\R^N_+$.
Since $u\in C^4(\R^N_+)$, then \eqref{v-representation} holds pointwise.

Finally, since  $P[g]\ge0$, 
for all $x,y\in\R^N_+$,
it follows that
\begin{equation*}
-\Delta u(x)>0,\quad\text{for every }~~ x\in\R^N_+.
\end{equation*}
This completes the proof.
\end{proof}

\begin{remark}
The Lemma \ref{lem-weighted} also indicates the necessity of $m>1$. Otherwise, if $m\le1$, by using \eqref{key1}, we have
\begin{equation*}
	u(x) \geq \liminf_{R\to\infty} B_{g,R}(x).
\end{equation*}
Moreover, for  $2(|x'|+x_N+1)<|z|<R$,  we have
\begin{equation*}
B_{g,R}(x)\ge c_x\int_{2(|x'|+x_N+1)}^Rr^{-m}\dd r=\left\lbrace 
\begin{aligned}
&c_{x}R^{1-m}, \ \text{if }\ m<1\\
&c_{x}\log R, \ \text{if } \ m=1
\end{aligned}
\right.
\rightarrow\infty, \quad	 \text{as} R\rightarrow+\infty
\end{equation*} 
then $u(x)\geq\infty$. This contradicts with $u(x)<\infty$. Thus we assume that $m>1$.
\end{remark}

The integral representation in Proposition~\ref{prop-representation} also yields the strict superharmonicity property of positive solutions to \eqref{Pg}, as stated in the following result.
\begin{corollary}
\label{cor-superharmonic}
Let $u$ be a positive classical solution satisfying the assumptions of
Proposition~\ref{prop-representation}. Then 
\begin{align*}
v:=-\Delta u>0
\quad\text{in }\R^N_+.
\end{align*}
\end{corollary}

\begin{proof}
From \eqref{v-representation}, we know that
\begin{equation*}
v(x)=P[g](x)+\lambda\int_{\R^N_+}G_2(x,y)
\I_\alpha(u^p)(y)u(y)^q\dd y>0,	
\end{equation*}
which leads to $u$ is strict superharmonicity.

Moreover, it follows Tonelli's theorem and the property of Green potentials that
\begin{equation*}
	G_N(x,y)=\int_{\R^N_+}G_2(x,z)G_2(z,y)\dd z,	
\end{equation*}
and
\begin{equation*}
	B_g(x)=\int_{\R^N_+}G_2(x,z)P[g](z)\dd z.	
\end{equation*}
Together with \eqref{rep-homogeneous} and \eqref{rep-forced}, we have
\begin{equation*}
u(x) = \int_{\mathbb{R}^N_+} G_2(x,z) \left[ P[g](z) + \lambda\int_{\mathbb{R}^N_+} G_2(z,y)\I_\alpha(u^p)(y)u(y)^q \, dy \right] dz.
\end{equation*}
which implies 
\begin{equation*}
 u(x)=\int_{\R^N_+}G_2(x,z)v(z)\dd z.
\end{equation*}
This completes the proof.
\end{proof}

\section{The homogeneous Navier problem}\label{sect3}
In this section, we prove Theorems~\ref{thm-homogeneous}. For the subcritical cases, we combine the Kelvin transform with the method of moving planes in integral form to establish the radial symmetry of positive solution to \eqref{Pg} with $g\equiv0$ on $\R^N_+$. Then the resulting one-dimensional reduction leads to the nonexistence results for \eqref{Pg}. The doubly critical case is proved by  using a cutoff funciton with respect to $\partial_N u$.

\subsection{The Kelvin transform}
Set
\begin{equation*}
V=\I_\alpha(u^p).
\end{equation*}
For each $z\in\partial\R^N_+$, define the inversion with center $z$ and
the corresponding Kelvin transforms by
\begin{equation*}
x^z=z+\frac{x-z}{|x-z|^2},
\quad
u_z(x)=|x-z|^{4-N}u(x^z),
\quad
w_z(x)=|x-z|^{-\alpha}V(x^z).
\end{equation*}
The inversion satisfies
\begin{equation*}
\dd(y^z)=|y-z|^{-2N}\,\dd y,
\quad
|x^z-y^z|
=\frac{|x-y|}{|x-z||y-z|}.
\end{equation*}
Moreover, the Navier Green function is conformally covariant in the
sense that
\begin{equation*}
G_N(x^z,y^z)
=
|x-z|^{N-4}|y-z|^{N-4}G_N(x,y).
\end{equation*}

Define the two Kelvin weights by
\begin{equation}\label{two-weights}
\tau_p=2N-\alpha-p(N-4),
\quad
\tau_q=2N-\alpha-(q+1)(N-4).
\end{equation}
Under the assumptions $p\leq p_c$ and $q\leq q_c$, we have 
$\tau_p\geq0$ and $\tau_q\geq0$.
The following lemma gives the integral system satisfied
by the Kelvin transforms, together with their decay
estimates at infinity.
\begin{lemma}
\label{lem-kelvin-system}
Let $u$ be a positive classical solution of the homogeneous problem
\eqref{Pg}, with $g\equiv0$, and let
$z\in\partial\R^N_+$. Then $u_z$ and $w_z$ satisfy
\begin{equation}\label{key4}
\left\{
\begin{aligned}
u_z(x)
&=\lambda\int_{\R^N_+}
G_N(x,y)|y-z|^{-\tau_q}
w_z(y)u_z(y)^q\,\dd y,\\
w_z(x)
&=\int_{\R^N_+}
\frac{|y-z|^{-\tau_p}u_z(y)^p}
{|x-y|^\alpha}\,\dd y
\end{aligned}
\right.
\quad x\in\R^N_+.
\end{equation}
Moreover, there exist constants $R_z>0$ and $C_z>0$ such that
\begin{equation}\label{kelvin-decay-general}
u_z(x)\leq C_z|x-z|^{3-N},
\quad
w_z(x)\leq C_z|x-z|^{-\alpha}
\end{equation}
for every $x\in\R^N_+$ satisfying $|x-z|\geq R_z$.
\end{lemma}

\begin{proof}
By a straightforward computation,  we have 
\begin{align*}
w_z(x)
=|x-z|^{-\alpha}
  \int_{\R^N_+}
  \frac{u(y^z)^p}{|x^z-y^z|^\alpha}
  |y-z|^{-2N}\,\dd y
=\int_{\R^N_+}
  \frac{|y-z|^{-\tau_p}u_z(y)^p}
       {|x-y|^\alpha}\,\dd y.
\end{align*}
and  
\begin{align*}
u_z(x)
&=\lambda |x-z|^{4-N}
  \int_{\R^N_+}
  G_N(x^z,y^z)V(y^z)u(y^z)^q
  |y-z|^{-2N}\,\dd y\\
&=\lambda\int_{\R^N_+}
  G_N(x,y)
  |y-z|^{(q+1)(N-4)+\alpha-2N}
  w_z(y)u_z(y)^q\,\dd y\\
&=\lambda\int_{\R^N_+}
  G_N(x,y)|y-z|^{-\tau_q}
  w_z(y)u_z(y)^q\,\dd y.
\end{align*}
This proves \eqref{key4}.

We next establish the estimates 
\eqref{kelvin-decay-general}. 
Since $u=0$ on $\partial\R^N_+$ and
$u\in C^1_{\mathrm{loc}}(\overline{\R^N_+})$, there exist
$\rho>0$ and $C_z>0$ such that
\begin{equation*}
u(\xi)
=
u(\xi',\xi_N)-u(\xi',0)
=
\int_0^{\xi_N}\partial_Nu(\xi',t)\,\dd t
\leq C_z\xi_N
\end{equation*}
for every $\xi=(\xi',\xi_N)\in B_\rho^+(z)$. If \(|x-z|\) is
sufficiently large, then \(x^z\in B_\rho^+(z)\), and
\begin{equation*}
(x^z)_N=\frac{x_N}{|x-z|^2}.
\end{equation*}
Consequently,
\begin{equation*}
u(x^z)
\leq C_z\frac{x_N}{|x-z|^2}
\leq C_z|x-z|^{-1}.
\end{equation*}
It follows
that
\begin{equation*}
u_z(x)
=
|x-z|^{4-N}u(x^z)
\leq C_z|x-z|^{3-N}.
\end{equation*}

Finally, by Lemma~\ref{lem-weighted}, for  \(|x-z|\)  sufficiently large, we
have
$
V(x^z)\leq C_z.
$
Therefore,
\begin{equation*}
w_z(x)
=
|x-z|^{-\alpha}V(x^z)
\leq C_z|x-z|^{-\alpha}.
\end{equation*}
This completes the proof of \eqref{kelvin-decay-general}.
\end{proof}

\subsection{The integral moving-plane argument}

In this subsection, we apply the method of moving planes to the
integral system obtained in Lemma~\ref{lem-kelvin-system}.  
Fix $z\in\partial\R^N_+$. We may assume that $z=0$ and that the moving
direction is the $x_1$-direction. For simplicity, write
\begin{equation*}
U:=u_0,\quad W:=w_0.
\end{equation*}

For $\mu<0$, define
\begin{equation*}
T_\mu=\{x\in\R^N_+:x_1=\mu\},
\quad
\Sigma_\mu=\{x\in\R^N_+:x_1<\mu\},
\end{equation*}
and let
\begin{equation*}
x^\mu=(2\mu-x_1,x_2,\ldots,x_N).
\end{equation*}
We use the notation
\begin{equation*}
U_\mu(x)=U(x^\mu),
\quad
W_\mu(x)=W(x^\mu).
\end{equation*}
Finally, set
\begin{equation*}
A_\mu=\{x\in\Sigma_\mu:U(x)>U_\mu(x)\},
\quad
B_\mu=\{x\in\Sigma_\mu:W(x)>W_\mu(x)\}.
\end{equation*}

To apply the moving-plane method to the integral system \eqref{key4},
we need the following Hardy-Littlewood Sobolev  inequality in \cite{Lieb}.
\begin{lemma}[HLS inequality]\label{HLS}
	Let $1<s,r<\infty$ and $0<\lambda<N$, $f\in L^{r}(\R^N)$ and $h\in  L^{s}(\R^N)$. There exists a sharp constant $C_{s,r,\lambda,N}$ such that
	\begin{equation*}
		\mid \int_{\R^{N}}\int_{\R^{N}}\dfrac{f(x)h(y)}{|x-y|^{\lambda}}dxdy\mid \leq C_{s,r,\lambda,N}\|f\|_{r}\|h\|_{s},
	\end{equation*}
	where
	\begin{equation*}
		\frac{1}{r}+\frac{1}{s}+\frac{\lambda}{N} =2.
	\end{equation*}
\end{lemma}
The functions on $\R^N_+$ below are extended by zero to
$\R^N$ when the Hardy--Littlewood--Sobolev inequality is applied. We next derive some essential estimates for the
moving-plane argument.

The following result is simple but useful.
\begin{lemma}\label{lem-kelvin-reflection}
	For every $\mu<0$ and $x\in\Sigma_\mu$, we have
	\begin{equation}\label{eq-kelvin-reflect-W}
		W(x)-W_\mu(x)=\int_{\Sigma_\mu}
		\left(\frac{1}{|x-y|^\alpha}-\frac{1}{|x^\mu-y|^\alpha}\right)
		\left(\frac{U(y)^p}{|y|^{\tau_p}}
		-\frac{U_\mu(y)^p}{|y^\mu|^{\tau_p}}\right)\dd y
	\end{equation}
	and
	\begin{equation}\label{eq-kelvin-reflect-U}
		\begin{aligned}
			U(x)-U_\mu(x)
			&=\lambda\int_{\Sigma_\mu}
			\bigl(G_N(x,y)-G_N(x^\mu,y)\bigr)\\[-2pt]
			&\hspace{3em}\times
			\left(\frac{W(y)U(y)^q}{|y|^{\tau_q}}
			-\frac{W_\mu(y)U_\mu(y)^q}{|y^\mu|^{\tau_q}}\right)\dd y .
		\end{aligned}
	\end{equation}
\end{lemma}

\begin{proof}
	By \eqref{key4}, we have
	\begin{align*}
		W(x)
		&=\int_{\R^N_+}\frac{U(y)^p}{|x-y|^\alpha |y|^{\tau_p}}\dd y\\
		&=\int_{\Sigma_\mu}\frac{U(y)^p}{|x-y|^\alpha |y|^{\tau_p}}\dd y
		+\int_{\R^N_+\setminus\Sigma_\mu}
		\frac{U(y)^p}{|x-y|^\alpha |y|^{\tau_p}}\dd y\\
		&=\int_{\Sigma_\mu}
		\frac{U(y)^p}{|x-y|^\alpha |y|^{\tau_p}}\dd y
		+\int_{\Sigma_\mu}
		\frac{U_\mu(y)^p}{|x-y^\mu|^\alpha |y^\mu|^{\tau_p}}\dd y
	\end{align*}
	and
	\[
	W_\mu(x)=\int_{\Sigma_\mu}
	\frac{U(y)^p}{|x^\mu-y|^\alpha |y|^{\tau_p}}\dd y
	+\int_{\Sigma_\mu}
	\frac{U_\mu(y)^p}{|x^\mu-y^\mu|^\alpha |y^\mu|^{\tau_p}}\dd y .
	\]
	Since $|x-y^\mu|=|x^\mu-y|$ and $|x^\mu-y^\mu|=|x-y|$,
	subtracting gives
	\begin{align*}
		W(x)-W_\mu(x)
		&=\int_{\Sigma_\mu}
		\left(\frac{1}{|x-y|^\alpha}-\frac{1}{|x^\mu-y|^\alpha}\right)
		\frac{U(y)^p}{|y|^{\tau_p}}\dd y\\
		&\quad-\int_{\Sigma_\mu}
		\left(\frac{1}{|x-y|^\alpha}-\frac{1}{|x^\mu-y|^\alpha}\right)
		\frac{U_\mu(y)^p}{|y^\mu|^{\tau_p}}\dd y .
	\end{align*}
	Combining the two integrals yields \eqref{eq-kelvin-reflect-W}.
	
	Similarly, the first equation in \eqref{key4} gives
	\begin{align*}
		U(x)
		&=\lambda\int_{\R^N_+}G_N(x,y)\frac{W(y)U(y)^q}{|y|^{\tau_q}}\dd y\\
		&=\lambda\int_{\Sigma_\mu}G_N(x,y)\frac{W(y)U(y)^q}{|y|^{\tau_q}}\dd y
		+\lambda\int_{\R^N_+\setminus\Sigma_\mu}
		G_N(x,y)\frac{W(y)U(y)^q}{|y|^{\tau_q}}\dd y\\
		&=\lambda\int_{\Sigma_\mu}G_N(x,y)\frac{W(y)U(y)^q}{|y|^{\tau_q}}\dd y
		+\lambda\int_{\Sigma_\mu}G_N(x,y^\mu)
		\frac{W_\mu(y)U_\mu(y)^q}{|y^\mu|^{\tau_q}}\dd y
	\end{align*}
	and
	\begin{align*}
		U_\mu(x)
		&=\lambda\int_{\Sigma_\mu}G_N(x^\mu,y)\frac{W(y)U(y)^q}{|y|^{\tau_q}}\dd y
		+\lambda\int_{\Sigma_\mu}G_N(x^\mu,y^\mu)
		\frac{W_\mu(y)U_\mu(y)^q}{|y^\mu|^{\tau_q}}\dd y .
	\end{align*}
	By \eqref{GN}, $G_N(x,y^\mu)=G_N(x^\mu,y)$ and
	$G_N(x^\mu,y^\mu)=G_N(x,y)$. Subtracting, we obtain
	\begin{align*}
		U(x)-U_\mu(x)
		&=\lambda\int_{\Sigma_\mu}
		\bigl(G_N(x,y)-G_N(x^\mu,y)\bigr)\frac{W(y)U(y)^q}{|y|^{\tau_q}}\dd y\\
		&\quad-\lambda\int_{\Sigma_\mu}
		\bigl(G_N(x,y)-G_N(x^\mu,y)\bigr)
		\frac{W_\mu(y)U_\mu(y)^q}{|y^\mu|^{\tau_q}}\dd y ,
	\end{align*}
	which gives \eqref{eq-kelvin-reflect-U}.
\end{proof}
\begin{lemma}\label{lem-contraction}
For every $\mu<0$, we have 
\begin{equation}\label{contract-W}
\|(W-W_\mu)_+\|_{L^s(\Sigma_\mu)}
\leq
C
\bigl\||x|^{-\tau_p}U^{p-1}\bigr\|_{L^t(A_\mu)}
\|(U-U_\mu)_+\|_{L^r(\Sigma_\mu)}
\end{equation}
and
\begin{align}
\|(U-U_\mu)_+\|_{L^r(\Sigma_\mu)}
\leq {}&
C
\bigl\||x|^{-\tau_q}WU^{q-1}\bigr\|_{L^{N/4}(A_\mu)}
\|(U-U_\mu)_+\|_{L^r(\Sigma_\mu)}
\notag\\
&+
C
\bigl\||x|^{-\tau_q}U^q\bigr\|_{L^t(B_\mu)}
\|(W-W_\mu)_+\|_{L^s(\Sigma_\mu)},
\label{contract-U}
\end{align}
where
$
r=\frac{2N}{N-4}$,
$
s=\frac{2N}{\alpha},
$ and $
t=\frac{2N}{N+4-\alpha}.
$
\end{lemma}

\begin{proof}
For $x,y\in\Sigma_\mu$, since 
$
|x-y|<|x^\mu-y|$,
and 
$
G_N(x,y)>G_N(x^\mu,y),
$
 using Lemma \ref{lem-kelvin-reflection} and the fact
\begin{equation*}
a^\gamma-b^\gamma
\leq \gamma a^{\gamma-1}(a-b)
\quad (a>b>0,\ \gamma>1),
\end{equation*}
we obtain 
\begin{equation*}
(W-W_\mu)_+(x)
\leq
C\int_{A_\mu}
\frac{|y|^{-\tau_p}U(y)^{p-1}
      (U-U_\mu)_+(y)}
     {|x-y|^\alpha}\,\dd y.
\end{equation*}
Applying the HLS inequality and Hölder's inequality, we have  
\begin{align*}
\|(W-W_\mu)_+\|_{L^s(\Sigma_\mu)}
&\leq
C
\bigl\{
|x|^{-\tau_p}U^{p-1}(U-U_\mu)_+
\bigr\|_{L^{2N/(2N-\alpha)}(A_\mu)}\\
&\leq
C
\bigl\||x|^{-\tau_p}U^{p-1}\bigr\|_{L^t(A_\mu)}
\|(U-U_\mu)_+\|_{L^r(\Sigma_\mu)},
\end{align*}
which proves \eqref{contract-W}.

Similarly, we get
\begin{align*}
(U-U_\mu)_+(x)
\leq {}&
C\int_{A_\mu}|x-y|^{4-N}|y|^{-\tau_q}
W(y)U(y)^{q-1}(U-U_\mu)_+(y)\,\dd y\\
&+
C\int_{B_\mu}|x-y|^{4-N}|y|^{-\tau_q}
U(y)^q(W-W_\mu)_+(y)\,\dd y.
\end{align*}
Using the HLS inequality and Hölder's
inequality again, we prove  \eqref{contract-U}.
\end{proof}

The above result provided the start point in moving plane argument for $\mu$ sufficiently negative.  By
\eqref{kelvin-decay-general},

We first verify the integrability of the coefficient functions
appearing in Eq.~\eqref{contract-W} and
Eq.~\eqref{contract-U}. By
Eq.~\eqref{kelvin-decay-general}, there exist
$R_1>1$ and $C>0$ such that
\begin{equation}\label{uv1}
	U(x)\leq C|x|^{3-N},
\quad
W(x)\leq C|x|^{-\alpha}
\end{equation}
for every $x\in\R^N_+$ with $|x|\geq R_1$.

Using \eqref{uv1} and the definitions of $\tau_p$ and $\tau_q$, 
we can easily get that 
\begin{equation*}
|x|^{-\tau_q}WU^{q-1}\in
L^{N/4}(\R^N_+\setminus B_1),
\end{equation*}
and
\begin{equation*}
|x|^{-\tau_p}U^{p-1},\quad
|x|^{-\tau_q}U^q
\in L^t(\R^N_+\setminus B_1).
\end{equation*}
Consequently, we  choose \(M>0\) such that
\begin{align*}
C\Bigl(
\bigl\||x|^{-\tau_q}WU^{q-1}\bigr\|_
 {L^{N/4}(\R^N_+\setminus B_M)}
+
\bigl\||x|^{-\tau_p}U^{p-1}\bigr\|_
 {L^t(\R^N_+\setminus B_M)}
\bigl\||x|^{-\tau_q}U^q\bigr\|_
 {L^t(\R^N_+\setminus B_M)}
\Bigr)
<\frac12.
\end{align*}
For  \(\mu<-M\), substituting
\eqref{contract-W} into \eqref{contract-U}, we have  
\begin{equation*}
\|(U-U_\mu)_+\|_{L^r(\Sigma_\mu)}
\leq
\frac12
\|(U-U_\mu)_+\|_{L^r(\Sigma_\mu)},
\end{equation*}
and hence \(U\leq U_\mu\) in \(\Sigma_\mu\). Equation
\eqref{contract-W} then gives \(W\leq W_\mu\) in \(\Sigma_\mu\).

Define
\begin{equation*}
\mu_0
=
\sup\bigl\{
\mu<0:
U\leq U_\rho,\ W\leq W_\rho
\text{ in }\Sigma_\rho
\text{ for every }\rho\leq\mu
\bigr\}.
\end{equation*}

\begin{proposition}\label{prop-rigidity}
Suppose that $\tau_p,\tau_q\geq0$. Then either $\mu_0=0$, or
\[
\tau_p=\tau_q=0,
\quad
U=U_{\mu_0},
\quad
W=W_{\mu_0}
\quad\text{in }\Sigma_{\mu_0}.
\]
\end{proposition}

\begin{proof}
By the definition of \(\mu_0\), we obtain
\begin{equation}\label{uv11}
	U\leq U_{\mu_0},
	\quad
	W\leq W_{\mu_0}
	\quad\text{in }\Sigma_{\mu_0}.
\end{equation}
Suppose first that at least one of
\(\tau_p,\tau_q\) is positive.  Assume that \(\mu_0<0\), by Lemma \ref{lem-kelvin-reflection}, we know that 
\begin{equation} \label{e3}
	U<U_{\mu_0},
	\quad
	W<W_{\mu_0}
	\quad\text{in }\Sigma_{\mu_0}.
\end{equation}

We claim that  the plane can be moved further to the right. More precisely,
there exists $0<\varepsilon<-\frac{\mu_0}{4}$ such that
\begin{equation*}
	U\leq U_\mu,\quad W\leq W_\mu
	\quad\text{in }\Sigma_\mu
\end{equation*}
for every $\mu\in[\mu_0,\mu_0+\varepsilon)$. This contradicts the
definition of $\mu_0$.
To prove the claim, 
We choose $M>0$ sufficiently large that
\begin{align*}
	C\Bigl(
	&\bigl\||x|^{-\tau_q}WU^{q-1}\bigr\|_
	{L^{N/4}(\R^N_+\setminus B_M)}
	+
	\bigl\||x|^{-\tau_p}U^{p-1}\bigr\|_
	{L^t(\R^N_+\setminus B_M)}
	\bigl\||x|^{-\tau_q}U^q\bigr\|_
	{L^t(\R^N_+\setminus B_M)}
	\Bigr)
	<\frac14.
\end{align*}

For $d>0$, set
\[
E_{M,d}
=
\left\{
x\in B_M\cap\Sigma_{\mu_0+\varepsilon}:
\operatorname{dist}(x,T_{\mu_0})<2d
\ \text{or}\ 0<x_N<d
\right\}.
\]
Since $\Sigma_{\mu_0+\varepsilon}$ stays away from the
origin and $U,W$ are locally bounded away from the origin,  taking 
\[
\Omega_{M,d}
=
\bigl(
\Sigma_{\mu_0+\varepsilon}\setminus B_M
\bigr)
\cup E_{M,d},
\]
we
may choose $d>0$ sufficiently small such that,
\begin{align}\label{moving-plane-smallness}
	C\Bigl(
	&\bigl\||x|^{-\tau_q}WU^{q-1}\bigr\|_
	{L^{N/4}(\Omega_{M,d})}
	\notag
	+
	\bigl\||x|^{-\tau_p}U^{p-1}\bigr\|_
	{L^t(\Omega_{M,d})}
	\bigl\||x|^{-\tau_q}U^q\bigr\|_
	{L^t(\Omega_{M,d})}
	\Bigr)
	<\frac12.
\end{align}
By \eqref{e3} and the continuity of $U_\mu$ and
$W_\mu$ with respect to $(x,\mu)$, there exists
$
0<\varepsilon<\min\{d,-\frac{\mu_0}{4}\}
$
such that
\[
U\leq U_\mu,
\quad
W\leq W_\mu,
\quad \text{on} ~
\left\{
x\in\overline{\Sigma_{\mu_0}}\cap\overline{B_M}:
\operatorname{dist}(x,T_{\mu_0})\geq2d,\quad
x_N\geq d
\right\}
\]
for every
$\mu\in[\mu_0,\mu_0+\varepsilon)$.

Denote \[
A_\mu
:=
\left\{
x\in\Sigma_\mu:
U(x)>U_\mu(x)
\right\},
\]
and 
\[
B_\mu
:=
\left\{
x\in\Sigma_\mu:
V(x)>V_\mu(x)
\right\}.
\]
then we can prove that $ A_\mu\cup B_\mu
\subset\Omega_{M,d}$.
Indeed, let
$x\in\Sigma_\mu\cap B_M$ and suppose that
$x\notin E_{M,d}$. Then
\[
x_N\geq d,
\quad
\operatorname{dist}(x,T_{\mu_0})\geq2d.
\]
Since
$
\mu-\mu_0<\varepsilon<d,
$
then
$x\in\Sigma_{\mu_0}$, and there holds
\[
U(x)\leq U_\mu(x),
\quad
W(x)\leq W_\mu(x).
\]
Therefore $x\notin A_\mu\cup B_\mu$, which shows that  $ A_\mu\cup B_\mu
\subset\Omega_{M,d}$.

Hence, by \eqref{contract-W} and 
\eqref{contract-U}, it follows that 
\begin{equation*}
	(U-U_\mu)_+=0
	\quad\text{in }\Sigma_\mu.
\end{equation*}
and 
\begin{equation*}
	(W-W_\mu)_+=0
	\quad\text{in }\Sigma_\mu,
\end{equation*}
from which we conclude that 
\begin{equation}\label{eq23}
	U\leq U_\mu,
	\quad
	W\leq W_\mu
	\quad\text{in }\Sigma_\mu
\end{equation}
for every $\mu\in[\mu_0,\mu_0+\varepsilon)$, contradicting the
definition of $\mu_0$. Hence $\mu_0=0$.

Suppose that $\tau_p=\tau_q=0$.  It suffices to consider $\mu_0<0$, and we also have \eqref{uv11}. Similarly, for $x,y\in\Sigma_{\mu_0}$, applying  Lemma \ref{lem-kelvin-reflection}, either
\begin{equation}\label{e4}
U=U_{\mu_0},
\quad
W=W_{\mu_0}
\quad\text{in }\Sigma_{\mu_0},	
\end{equation}
or \eqref{e3} holds. 

We assume that \eqref{e3} holds. Fix
$
0<\varepsilon<-\frac{\mu_0}{2}.
$
For $\mu_0<\mu<\mu_0+\varepsilon$, we have
\[
A_\mu\cup B_\mu\subset\Sigma_{\mu_0+\varepsilon}.
\]
Since $\Sigma_{\mu_0+a}$ stays away from the origin, by continuity  at $\mu_0$ and 
using the dominated convergence theorem, we   yield
\[
\|WU^{q-1}\|_{L^{N/4}(A_\mu)}
+
\|U^{p-1}\|_{L^t(A_\mu)}
\|U^q\|_{L^t(B_\mu)}
\rightarrow0
\]
as $\mu\rightarrow\mu_0$.
Substituting \eqref{contract-W} into
\eqref{contract-U}, we also obtain \eqref{eq23}, for every $\mu\in[\mu_0,\mu_0+\varepsilon)$. This contradicts the definition of $\mu_0$, and hence we arrive at \eqref{e4}. The proof is completed.
\end{proof}

Next, we repeating the moving-plane argument from the opposite direction to get
\begin{equation*}
	U(x_1,x'',x_N)=U(-x_1,x'',x_N),\quad
	x''\in\R^{N-2}.
\end{equation*}
Thus $U$ is symmetric with respect to the hyperplane
$\{x_1=0\}$, and hence we obtain the symmetry of $u$.
Since the  $x_{1}$ and $z\in\partial\R^N_+$ can be chosen arbitrarily, there exists a positive function $h$ on $(0,\infty)$ such
that
\begin{equation*}
	u(x',x_N)=h(x_N), \quad
	x'\in\R^{N-1}.
\end{equation*}
In addition, by the definition of \(V\), it follows that 
there exists a function $k$ on $(0,\infty)$ such that
\begin{equation*}
	V(x',x_N)=k(x_N), \quad
	x'\in\R^{N-1}.
\end{equation*}

\begin{theorem}\label{thm-homogeneous-noncritical}
Let $g\equiv0$ and $0<\alpha<\min\{8,N\}$. Assume that
\begin{equation}\label{pqsub}
1<p\leq p_c,
\qquad
1<q\leq q_c,
\qquad
(p,q)\neq(p_c,q_c).	
\end{equation}
Then problem \eqref{Pg} has no positive classical solution
for any $\lambda>0$.
\end{theorem}

\begin{proof}
	Suppose that $u$ is a positive classical solution of \eqref{Pg} with $g\equiv0$ on $\R_+^N$. By \eqref{pqsub}, we have 
\[
\tau_p,\tau_q\geq0,
\qquad
\tau_p+\tau_q>0.
\]
From Proposition~\ref{prop-rigidity}, we obtain  
\begin{equation*}
u(x',t)=h(t),
\quad
V(x',t)=k(t),\quad
 x'\in\R^{N-1},~ t>0.
\end{equation*}
Set
\begin{equation*}
v(t)=-h''(t),\quad t>0.
\end{equation*}
Applying Proposition~\ref{prop-representation} and the homogeneous Navier
boundary conditions, we deduce that
\begin{equation*}
v(t)>0\quad(t>0),
\quad
h(0)=v(0)=0.
\end{equation*}
The equation in \eqref{Pg} reduces to
\[
-v''(t)
=
\lambda k(t)h(t)^q
>0,
\quad t>0.
\]
Hence $v''(t)<0$ for every $t>0$, so $v'$ is strictly
decreasing.

We claim that
\[
v'(t)\geq0
\quad\text{for every }t>0.
\]
Suppose, to the contrary, that
$v'(t_1)<0$ for some $t_1>0$. Since $v'$ is decreasing,
\[
v'(t)\leq v'(t_1)<0
\quad\text{for every }t\geq t_1.
\]
Integrating this inequality over $[t_1,t]$, we obtain
\[
v(t)
\leq
v(t_1)+v'(t_1)(t-t_1)
\quad\text{for every }t\geq t_1.
\]
The right-hand side tends to $-\infty$ as $t\to\infty$.
This contradicts
\[
v(t)>0
\quad\text{for every }t>0.
\]
Therefore,
\[
v'(t)\geq0
\quad\text{for every }t>0,
\]
and hence $v$ is nondecreasing on $(0,\infty)$.

Fix $t_0>0$. Since $v$ is nondecreasing and
$v(t_0)>0$, we have
\[
h''(t)
=
-v(t)
\leq
-v(t_0)<0
\quad\text{for every }t\geq t_0.
\]
Integrating twice over $[t_0,t]$, we have
\[
h(t)
\leq
h(t_0)
+h'(t_0)(t-t_0)
-\frac{v(t_0)}{2}(t-t_0)^2
\quad\text{for every }t\geq t_0.
\]
Since $v(t_0)>0$, the right-hand side tends to $-\infty$
as $t\to\infty$. Thus $h(t)<0$ for all sufficiently large
$t$, contradicting the positivity of $u$.
The proof is finished.

\end{proof}

\subsection{The doubly critical endpoint}

The argument in the preceding subsection does not cover the critical
case $(p,q)=(p_c,q_c)$.  We therefore use a different
argument.  We test \eqref{Pg} with the cut-off function
$\psi_R\partial_Nu$.  Since $q=p-1$, the nonlocal term can be
symmetrized, and the finite-energy assumptions imply that all error
terms tend to zero as $R\to\infty$.   

For the critical case $(p,q)=(p_c,q_c)$, \eqref{Pg} has a variational structure. 
Let
$\mathcal D^{2,2}_{N}(\R^N_+)$ be the completion under the norm
$\|\Delta u\|_2$ of
\begin{equation*}
	\mathcal C_N=\{\varphi|_{\overline{\R^N_+}}:\varphi\in C_c^\infty(\R^N),
	\ \varphi=0\text{ on }\partial\R^N_+\}.
\end{equation*}
Assume that $u\in\mathcal D^{2,2}_{N}(\R^N_+)$, by Sobolev inequality and Hardy-Littlewood-Sobolev inequality \cite{Lieb}, it holds
\begin{equation}\label{le1}
	\iint_{\R^N_+\times\R^N_+}
	\frac{u(x)^pu(y)^p}{|x-y|^\alpha}\dd x\dd y<\infty.	
\end{equation}

\begin{theorem}\label{thm-critical}
Let $g\equiv0$, $0<\alpha<\min\{8,N\}$, and
$(p,q)=(p_c,q_c)$. Then problem \eqref{Pg} has no positive
classical solution for any $\lambda>0$.
\end{theorem}

\begin{proof}
	We first exclude solutions satisfying the additional energy conditions $u\in\mathcal D_N^{2,2}(\R^N_+)$.
	Suppose that $u\in\mathcal D_N^{2,2}(\R^N_+)$ is a positive solution of \eqref{Pg} with $g\equiv0$ on $\R_+^N$.
For $w\in\mathcal C_N$, define its odd extension across the 
boundary by
$$
\widetilde w(x',x_N)
=
\begin{cases}
w(x',x_N),&x_N>0,\\
-w(x',-x_N),&x_N<0.
\end{cases}
$$
Since $w=0$ on $\partial\R^N_+$, then 
$
\widetilde w\in H^2(\R^N).
$
Moreover,
\[
\|\Delta\widetilde w\|_{L^2(\R^N)}
=
\sqrt2\,
\|\Delta w\|_{L^2(\R^N_+)}.
\]
By the Fourier transform and the Sobolev inequalities in $\R^N$, we have
\begin{equation}\label{navier-energy-embeddings}
\|D^2w\|_{L^2(\R^N_+)}
+
\|\nabla w\|_{L^{2N/(N-2)}(\R^N_+)}
+
\|w\|_{L^{2N/(N-4)}(\R^N_+)}
\leq
C\|\Delta w\|_{L^2(\R^N_+)},
\end{equation}
together with the density of $\mathcal D_N^{2,2}(\R^N_+)$, it follows that 
\[
\|D^2u\|_{L^2(\R^N_+)}
+
\|\nabla u\|_{L^{2N/(N-2)}(\R^N_+)}
+
\|u\|_{L^{2N/(N-4)}(\R^N_+)}
\leq
C\|\Delta u\|_{L^2(\R^N_+)}.
\]

For $R>0$, let $\psi\in C_c^\infty([0,\infty))$ be a cut-off function such that
\begin{equation*}
	\left\lbrace 
	\begin{aligned}
		&0\le\psi\le1,\ \ &&\mbox{in}~[0,\infty)\\
		&\psi=1,\ \ &&\mbox{in}~[0,1]\\
		&\psi=0,\ \ &&\mbox{in}~[2,\infty).
	\end{aligned}
	\right. 
\end{equation*}
Set $\psi_R(x)=\psi(|x|/R)$.  Then 
$|\nabla^k\psi_R|\le C_kR^{-k}$ and
\begin{equation*}
\partial_N\psi_R=0,\ \ \mbox{on}~\partial\R^N_+.	
\end{equation*}
Set $v=-\Delta u$ and $f=u^p$. By Proposition~\ref{prop-representation},
$
u>0$ and $v>0$ in 
$\R^N_+$.
Moreover,  we know from Lemma~\ref{lem-boundary-regularity} that 
$
u\in C_{\mathrm{loc}}^{3,\gamma}
\bigl(\overline{\R^N_+}\bigr)$ and 
$
v\in C_{\mathrm{loc}}^{1,\gamma}
\bigl(\overline{\R^N_+}\bigr)
$
for every $0<\gamma<1$. Multiplying \eqref{Pg} by
$\psi_R\partial_Nu$ and integrating by parts, using
$u=v=0$ and $\partial_N\psi_R=0$ on $\partial\R^N_+$, we obtain
\begin{equation*}
	\int_{\R^N_+}\Delta^2u\,\psi_R\partial_Nu\dd x
	=\int_{\partial\R^N_+}\psi_R\partial_\nu u\,\partial_\nu v\dd x'
	+E_R,
\end{equation*}
where
\begin{equation*}
	\begin{aligned}
	 E_{R}={}&-\frac12\int_{\R^N_+}(\partial_N\psi_R)(\Delta u)^2\dd x
	+2\int_{\R^N_+}\Delta u\,\nabla\psi_R\cdot\nabla\partial_Nu\dd x
	\\
	&+\int_{\R^N_+}\Delta u\,(\Delta\psi_R)\partial_Nu\dd x.
	\end{aligned}
\end{equation*}
Since 
$\partial_Nf=p u^{p-1}\partial_Nu$, we have 
\begin{equation}\label{critical-cutoff-identity}
	\int_{\partial\R^N_+}\psi_R\partial_\nu u\,\partial_\nu v\dd x'
	=\frac{\lambda}{p}J_R-E_R,
\end{equation}
where
\begin{equation*}
 J_R=\int_{\R^N_+}\psi_R(x)\I_\alpha(f)(x)\partial_Nf(x)\dd x.	
\end{equation*}	
Thus it remains to show that both $J_R$ and $E_R$ tend to zero as
$R\to\infty$. We first estimate the nonlocal term $J_R$, which is
well defined by the local regularity of $u$ and
Lemma~\ref{lem-weighted}.

Let $\chi\in C_c^\infty(\R^N)$ be an even radial function
satisfying
\[
0\leq\chi\leq1,\quad
\chi=1\ \text{in }B_1,\quad
\chi=0\ \text{outside }B_2,
\]
and set
\[
\chi_L(x)=\chi(x/L),
\quad
f_L=\chi_Lf.
\]
For $L>4R$ and  $\varepsilon>0$, define
\begin{equation}\label{key8}
J_{R,\varepsilon,L}
=
\int_{\R^N_+}
\psi_R(x)
\left(
\int_{\R^N_+}
K_\varepsilon(x,y)f_L(y)\,\dd y
\right)
\partial_Nf_L(x)\,\dd x
\end{equation}
where \[
K_\varepsilon(x,y)
=
\bigl(|x-y|^2+\varepsilon^2\bigr)^{-\alpha/2}.
\]
Since $f_L$ is compactly supported and has zero trace on
$\partial\R^N_+$, by 
integrating  by parts with respect to $x_N$ and interchanging $x$ and $y$,  we obtain
\[
J_{R,\varepsilon,L}
=
-\frac12
\int_{\R^N_+}\int_{\R^N_+}
f_L(x)f_L(y)Q_{R,\varepsilon}(x,y)
\,\dd x\,\dd y,
\]
where
\[
\begin{aligned}
Q_{R,\varepsilon}(x,y)
={}&
\bigl[
\partial_N\psi_R(x)+\partial_N\psi_R(y)
\bigr]K_\varepsilon(x,y)
+
\bigl[
\psi_R(x)-\psi_R(y)
\bigr]
\partial_{x_N}K_\varepsilon(x,y).
\end{aligned}
\]
By the mean-value theorem, we have 
\[
|\psi_R(x)-\psi_R(y)|
\leq
\frac{C}{R}|x-y|.
\]
Moreover,
\[
\left|
\partial_{x_N}K_\varepsilon(x,y)
\right|
\leq
C
\frac{|x-y|}
{|x-y|^2+\varepsilon^2}
K_\varepsilon(x,y).
\]
It follows that
\begin{equation*}\label{Q-bound}
|Q_{R,\varepsilon}(x,y)|
\leq
\frac{C}{R}K_\varepsilon(x,y)
\leq
\frac{C}{R|x-y|^\alpha}.
\end{equation*}

According to \eqref{le1} and the dominated convergence theorem, by letting $\varepsilon\rightarrow0$ and $L\to\infty$ in \eqref{key8}, we obtain
\begin{equation}\label{key9}
	|J_R|
	\leq \frac{C}{R}
	\iint_{\R^N_+\times\R^N_+}
	\frac{u^p(x)u^p(y)}{|x-y|^\alpha}\dd x\dd y
	\rightarrow0
	\quad\text{as }R\to\infty.
\end{equation}

We next estimate  $E_R$. Applying the
Sobolev inequality \eqref{navier-energy-embeddings} and H\"older's
inequality, we yield 
\begin{equation*}
	\begin{aligned}
		|E_R|
		&\le \frac{C}{R}\|\Delta u\|_{L^2(A_R)}^2
		+\frac{C}{R}\|\Delta u\|_{L^2(A_R)}
		\|D^2u\|_{L^2(A_R)}\\
		&\quad+\frac{C}{R^2}|A_R|^{1/N}
		\|\Delta u\|_{L^2(A_R)}
		\|\nabla u\|_{L^{2N/(N-2)}(A_R)}.
	\end{aligned}
\end{equation*}
where $A_R=(B_{2R}\setminus B_R)\cap\R^N_+$. Since
$|A_R|^{1/N}\leq CR$,  by \eqref{navier-energy-embeddings}, we deduce 
\begin{equation*}
|E_R|\rightarrow0
\quad\text{as }R\to\infty.	
\end{equation*}
Combining \eqref{key9} with \eqref{critical-cutoff-identity}, we get
\begin{equation}\label{normal-cutoff-limit}
	\int_{\partial\R^N_+}\psi_R\partial_\nu u\,\partial_\nu v\dd x'
	=\frac{\lambda}{p}J_R-E_R\rightarrow0,
\end{equation}
as  $R\rightarrow\infty$.

Finally, Proposition~\ref{prop-representation} gives $u,v>0$ in
$\R^N_+$, while $u=v=0$ on $\partial\R^N_+$. Applying the Hopf
boundary lemma to
\begin{equation*}
	\left\lbrace 
	\begin{aligned}
		&-\Delta u=v\\
		&-\Delta v=\lambda\I_\alpha(u^p)u^{p-1}
	\end{aligned}\quad \text{in}\ \R^N_+,
	\right. 
\end{equation*}
 we obtain
\begin{equation*}
\partial_\nu u<0~\quad \mbox{and}\quad\partial_\nu v<0 \quad \text{on}\ \partial\R^N_+.
\end{equation*}
Fix $R_0>0$ and set
$D'_{R_0}=\{x'\in\R^{N-1}:|x'|<R_0\}$. Then
$
c_0:=\int_{D'_{R_0}}\partial_\nu u\,\partial_\nu v\dd x'>0.
$
For every $R\geq R_0$, we have $\psi_R=1$ on
$D'_{R_0}\times\{0\}$, and therefore
\begin{equation*}
\int_{\partial\R^N_+}\psi_R\partial_\nu u\,\partial_\nu v\dd x'
\geq c_0>0.
\end{equation*}
This contradicts \eqref{normal-cutoff-limit} and excludes
all positive classical solutions $u\in\mathcal D^{2,2}_{N}(\R^N_+)$ to \eqref{Pg}.

We now consider an arbitrary positive classical solution of
\eqref{Pg} in the sense of Definition~\ref{def-classical}.
Notiece that  the Kelvin transform center $z$ is arbitrary. After a 
translation and rotation, we may take $z=0$.
  By Proposition~\ref{prop-rigidity}, 
 the
Kelvin transform $U $ and  $V$ are  radially symmetric about the limiting  hyperplane  $T_{\mu_0}$. Hence,  $u$ is
radially symmetric  about  hyperplane  $T_{\mu_0}$.

For $\mu_{0}=0$,  there exists $h:(0,\infty)\to(0,\infty)$ such that
\[
u(x',t)=h(t).
\]
Set $v(t)=-h''(t)$.
 Analogue to the arguments to 
Proposition~\ref{prop-representation} 
we can also obtain that  $v'\geq0$.

For 
$\mu_0<0$,  it follows from Proposition~\ref{prop-rigidity} that 
\[
U=U_{\mu_0},
\qquad
W=W_{\mu_0} 
\quad\text{in }\Sigma_{\mu_0}.
\]
Reflection across $T_{\mu_0}$ maps the origin to the boundary
point $2\mu_0e_1\neq0$. 
 Since $U$ is $C^2$ up to the boundary
near $2\mu_0e_1\neq0$, then the identity
$
U(x)=U(x^{\mu_0})
$
shows that $U$ is also $C^2$ up to the boundary near the origin.
Consequently, there exist $\rho>0$ and $C>0$ such that
\[
|U(x)|+|\nabla U(x)|+|D^2U(x)|
\leq C,
\qquad x\in B_\rho^+(0), 
\]
from which we can conclude that 
\begin{equation}\label{critical-decay}
|D^ju(x)|
\leq
C|x|^{4-N-j},
\qquad j=0,1,2,
\end{equation}
for all sufficiently large $|x|$. By \eqref{critical-decay} and using the  local regularity, we have
\[
\Delta u\in L^2(\R^N_+),
\qquad
u\in L^{2N/(N-4)}(\R^N_+).
\]

We next verify that
$u\in\mathcal D_N^{2,2}(\R^N_+)$.
Using the cutoff $\psi_R$ defined above and setting
\[
A_R=(B_{2R}\setminus B_R)\cap\R^N_+,
\]
we obtain
\[
\begin{aligned}
\|\Delta(u-\psi_Ru)\|_{L^2(\R^N_+)}^2
&\leq
C\int_{\R^N_+\setminus B_R}|\Delta u|^2\,\dd x
+
C\int_{A_R}
\left(
R^{-2}|\nabla u|^2+R^{-4}|u|^2
\right)\dd x\\
&\leq
CR^{4-N}
\rightarrow0, \quad \text{as}~ R\rightarrow+\infty.
\end{aligned}
\]

For each fixed $R$,  $\psi_Ru
\in H^2(\R^N_+)$ and 
its odd extension belongs to $H^2(\R^N)$. 
Let $w$ denote the odd extension of $\psi_Ru$, and let
$\rho_\varepsilon$ be a standard radial mollifier. Set
\[
w_\varepsilon=\rho_\varepsilon*w.
\]
Then
\[
w_\varepsilon\in C_c^\infty(\R^N),
\qquad
w_\varepsilon(x',-x_N)
=-w_\varepsilon(x',x_N),
\]
and
\[
w_\varepsilon\rightarrow w
\quad\text{in }H^2(\R^N) \quad \text{as}~ \varepsilon\rightarrow0.
\]
In particular, $w_\varepsilon=0$ on $\partial\R^N_+$.
Thus
\[
\varphi_\varepsilon
:=w_\varepsilon|_{\overline{\R^N_+}}
\in\mathcal C_N,
\quad
\varphi_\varepsilon\rightarrow\psi_Ru
\quad\text{in }H^2(\R^N_+), \quad \text{as}~ \varepsilon\rightarrow0.
\]
Consequently, we obtain
$
u\in\mathcal D_N^{2,2}(\R^N_+), 
$ which is impossible.
We  complete the proof.
\end{proof}
\begin{proof}[Proof of Theorem~\ref{thm-homogeneous}]
Combining Theorem~\ref{thm-homogeneous-noncritical} and 
Theorem~\ref{thm-critical}, we complete the proof of Theorem~\ref{thm-homogeneous}.
\end{proof}

\section{Sharp potential estimates}\label{sharp estimates}
This section establishes the potential estimates needed for the nonexistence and existence results. We first obtain  the asymptotic behavior of the linear boundary potential $B_g$. We then estimate the Riesz potential and its contribution through the Navier Green operator.

Let $\langle x\rangle=1+|x|$ and, for $\sigma\in\R$, define
\begin{equation*}
 \omega_\sigma(x)=x_N\langle x\rangle^{-\sigma-1}.
\end{equation*}
We also fix the non-tangential cone
\begin{equation*}
 \Gamma=\{x\in\R^N_+:x_N>|x|/2,\ |x|>2\}.
\end{equation*}

\begin{lemma}\label{lem-Bg-size}
Assume that $m>1$ and that $g$ satisfies
\eqref{g-two-sided}. 
Set
$\delta=\min\{m-2,N-3\}$.  Then
\begin{equation}\label{Bg-size}
 B_g(x)\simeq
 \begin{cases}
  \omega_\delta(x),&m\ne N-1,\\
  \omega_{N-3}(x)\log(2+|x|),&m=N-1,
 \end{cases} 
 \quad x\in\R^N_+.
\end{equation}
In particular, there exists $c>0$ such that
$B_g(x)\ge c|x|^{-\delta}$ for every $x\in\Gamma$.
\end{lemma}

\begin{proof}
	For $x\in\R^N_+$, 
set
$
R=2+|x|
$
and
$
I_m(x)
:=
\int_{\R^{N-1}}
\frac{\langle z\rangle^{-m}}
{\bigl(|x'-z|^2+x_N^2\bigr)^{(N-2)/2}}
\,\dd z.
$
By \eqref{Bg-def} and \eqref{g-two-sided}, we have
$B_g(x)\simeq x_NI_m(x)$.
A direct computation shows that
\begin{equation*}
H_m(R):=
\int_{|z|<R}\langle z\rangle^{-m}\,\dd z\simeq
\begin{cases}
R^{N-1-m},
&1<m<N-1,\\
\log R,
&m=N-1,\\
1,
&m>N-1.
\end{cases}
\end{equation*}
We claim that
\begin{equation}\label{Im-estimate}
I_m(x)\simeq R^{2-N}H_m(R).
\end{equation}

If $2\leq R\leq8$, then $|x|\leq6$. Restricting the
integral to $|z|<1$, we can obtain   $I_m(x)\geq c$, whereas splitting
the integral into $|z-x'|<1$ and $|z-x'|\geq1$, and using
$
|x'-z|^{2-N}\in L_{\mathrm{loc}}^1(\R^{N-1}),
$
together with $m>1$, we find $I_m(x)\leq C$. Hence
we may therefore assume that $R>8$.
For the lower bound, if \(|z|<R/4\), then
\begin{equation*}
|x'-z|^2+x_N^2
\leq
\bigl(|x'|+|z|\bigr)^2+x_N^2
\leq CR^2.
\end{equation*}
Hence
\begin{align}
I_m(x)
\geq
cR^{2-N}\int_{|z|<R/4}\langle z\rangle^{-m}\,\dd z 
\geq
cR^{2-N}H_m(R).
\label{Im-lower}
\end{align}

For the upper bound, write
$
\R^{N-1}=D_1\cup D_2\cup D_3,
$
where
\begin{equation*}
D_1=\{|z-x'|<R/4\},
\quad
D_2=\{|z|<2R\}\setminus D_1,
\quad
D_3=\{|z|\geq2R\}.
\end{equation*}
Let
\begin{equation*}
I_j
:=
\int_{D_j}
\frac{\langle z\rangle^{-m}}
{\bigl(|x'-z|^2+x_N^2\bigr)^{(N-2)/2}}
\,\dd z,
\quad 1\leq j\leq3.
\end{equation*}

We first estimate \(I_1\). If \(|x'|\geq R/2\), then
\(\langle z\rangle\simeq R\) on \(D_1\), and
\begin{align*}
I_1
\leq
CR^{-m}\int_0^{R/4}
\frac{r^{N-2}}
{\bigl(r^2+x_N^2\bigr)^{(N-2)/2}}
\,\dd r
\leq CR^{1-m}
\leq CR^{2-N}H_m(R).
\end{align*}
If \(|x'|<R/2\), then
$
|x|=R-2\geq\frac{3R}{4}
$
and 
$
x_N^2
=|x|^2-|x'|^2
\geq
\frac{5R^2}{16}.
$
Thus, we have 
\begin{align*}
I_1
&\leq
CR^{2-N}
\int_{D_1}\langle z\rangle^{-m}\,\dd z
\leq
CR^{2-N}H_m(2R)
\leq
CR^{2-N}H_m(R).
\end{align*}

For \(z\in D_2\), one has \(|x'-z|\geq R/4\), and hence
\begin{align*}
I_2
\leq
CR^{2-N}\int_{|z|<2R}\langle z\rangle^{-m}\,\dd z
\leq
CR^{2-N}H_m(R).
\end{align*}

For \(z\in D_3\), since \(|x'|\leq|x|<R\) and 
$
|x'-z|
\geq\frac{|z|}{2}.
$
we obtain 
\begin{align*}
I_3
\leq
C\int_{|z|\geq2R}|z|^{2-N-m}\,\dd z 
\leq
CR^{2-N}H_m(R).
\end{align*}
 Therefore, combining the estimates for $I_1$, $I_2$, and $I_3$, we obtain
 $$
I_m(x)\leq CR^{2-N}H_m(R).
$$
Together with \eqref{Im-lower}, we  prove
\eqref{Im-estimate}.
Since \(R\simeq\langle x\rangle\), this is equivalent to
\eqref{Bg-size}.

Finally, \(x_N\simeq|x|\) for \(x\in\Gamma\). Hence
\begin{equation*}
B_g(x)\geq c|x|^{-\delta},
\quad x\in\Gamma,
\end{equation*}
and the proof is complete.
\end{proof}

Lemma~\ref{lem-Bg-size} shows that the boundary potential $B_g$ has the same
decay profile as $\omega_\delta$, up to a logarithmic factor at $m=N-1$.
This leads us to consider the estimate of $\I_\alpha(\omega_\sigma^p)$.

\begin{lemma}\label{lem-riesz-weight}
Let $0<\sigma\le N-3$ and $p\sigma>N-\alpha$.  Set
\begin{equation*}
 \eta_\sigma=\alpha-\max\{0,N-p\sigma\}>0.
\end{equation*}
Then
\begin{equation}\label{Riesz-upper}
 \I_\alpha(\omega_\sigma^p)(x)
 \le C\langle x\rangle^{-\eta_\sigma}
 \begin{cases}
  1,&p\sigma\ne N,\\
  \log(2+|x|),&p\sigma=N,
 \end{cases}
 \quad  x\in \R^N_+.
\end{equation}
For $x\in\Gamma$ and $|x|$ sufficiently large, the reverse inequality
holds with a possibly different constant.
\end{lemma}

\begin{proof}
For $x\in\R^N_+$,  we may take  $R=2+|x|$ large enough.
For $|y|<R/2$, since
$\omega_\sigma(y)\le C\langle y\rangle^{-\sigma}$
and $|x-y|\ge cR$, we have
\begin{align*}
\int_{|y|<R/2}
\frac{\omega_\sigma(y)^p}{|x-y|^\alpha}\,\dd y
&\le CR^{-\alpha}
\left(1+\int_1^R r^{N-1-p\sigma}\,\dd r\right)
\\
&\le C
\begin{cases}
R^{N-\alpha-p\sigma},&p\sigma<N,\\
R^{-\alpha}\log R,&p\sigma=N,\\
R^{-\alpha},&p\sigma>N.
\end{cases}
\end{align*}

For $|x-y|<R/2$ and $|y|\ge R/2$, we have $\langle y\rangle\simeq R$. 
 Hence
\begin{equation*}
\begin{aligned}
\int_{\substack{|x-y|<R/2\\|y|\ge R/2}}
\frac{\omega_\sigma(y)^p}{|x-y|^\alpha}\,\dd y
\le CR^{-p\sigma}
\int_{|x-y|<R/2}|x-y|^{-\alpha}\,\dd y
\le CR^{N-\alpha-p\sigma}.
\end{aligned}
\end{equation*}

On the remaining region, where
$|y|\ge R/2$ and $|x-y|\ge R/2$, we obtain
\begin{equation*}
\begin{aligned}
&\int_{\substack{|y|\ge R/2\\|x-y|\ge R/2}}
\frac{\omega_\sigma(y)^p}{|x-y|^\alpha}\,\dd y
\le
CR^{N-\alpha-p\sigma}
+C\int_{2R}^\infty
r^{N-1-\alpha-p\sigma}\,\dd r
\le CR^{N-\alpha-p\sigma},
\end{aligned}
\end{equation*}
Combining these estimates proves \eqref{Riesz-upper}.

We next establish the lower bound in $\Gamma$.
Let $x\in\Gamma$ with $|x|=R$ sufficiently large.
If $p\sigma\le N$, restricting the integral to
$\Gamma\cap\{2<|y|<R/4\}$, it follows that 
\begin{equation*}
\begin{aligned}
\I_\alpha(\omega_\sigma^p)(x)
&\ge cR^{-\alpha}
\int_2^{R/4}r^{N-1-p\sigma}\,\dd r
\ge c
\begin{cases}
R^{N-\alpha-p\sigma},&p\sigma<N,\\
R^{-\alpha}\log R,&p\sigma=N.
\end{cases}
\end{aligned}
\end{equation*}
If $p\sigma>N$, by the integration over a fixed
bounded subset of $\Gamma$, we  yield
\begin{equation*}
\I_\alpha(\omega_\sigma^p)(x)
\ge cR^{-\alpha}.
\end{equation*}
This completes the proof.
\end{proof}

We now combine the Riesz potential estimate with the weighted power $\omega_\sigma^q$ and then study the Navier Green potential. The following estimate provides the key bound for the nonlinear term in the existence argument.

\begin{lemma}\label{lem-weighted-kernels}
Let $0<\sigma\le N-3$, $q>1$, and $\eta>0$.  If
\begin{equation*}
 \eta+(q-1)\sigma>4,
\end{equation*}
then
\begin{equation}\label{Green-upper}
 \G\bigl[\langle\cdot\rangle^{-\eta}\omega_\sigma^q\bigr](x)
 :=\int_{\R^N_+}G_N(x,y)\langle y\rangle^{-\eta}
 \omega_\sigma(y)^q\dd y
 \le C\omega_\sigma(x), \quad  x\in \R^N_+.
\end{equation}
The same estimate holds when
$\eta+(q-1)\sigma=4$ and $\sigma<N-3$.  If
$\eta+(q-1)\sigma=4$ and $\sigma=N-3$, then
\begin{equation}\label{Green-critical-log}
 \G\bigl[\langle\cdot\rangle^{-\eta}
 \omega_{N-3}^q\bigr](x)
 \le C\omega_{N-3}(x)\log(2+|x|),
\end{equation}
and the reverse inequality holds for $x\in\Gamma$ with $|x|$ large.
\end{lemma}

\begin{proof}
Set
$$
H(y)
:=
\langle y\rangle^{-\eta}\omega_\sigma(y)^q
=
y_N^q\langle y\rangle^{-\eta-q(\sigma+1)}
$$
and
$
\beta=\eta+(q-1)\sigma.
$
We consider $R=2+|x|$ sufficiently large, and decompose \(\R^N_+\) into
$
\R^N_+=E_1\cup E_2\cup E_3\cup E_4,
$
where
\begin{equation*}
E_1=\{|y|<R/2\},
\quad
E_2=\{|x-y|<R/2\}\setminus E_1,
\end{equation*}
\begin{equation*}
E_3=\{R/2\leq |y|\leq2R,\ |x-y|\geq R/2\},
\quad
E_4=\{|y|>2R\}.
\end{equation*}

For \(y\in E_1\), since  \(|x-y|\geq R/4\), by \eqref{GN-estimate}, we have 
\begin{align}
\int_{E_1}G_N(x,y)H(y)\,\dd y
&\leq
Cx_NR^{2-N}
\int_{|y|<R/2}
y_N^{q+1}
\langle y\rangle^{-\eta-q(\sigma+1)}
\,\dd y \notag\\
&\leq
Cx_NR^{2-N}
\left(
1+\int_1^Rr^{N-\eta-q\sigma}\,\dd r
\right).
\label{green-inner}
\end{align}
Suppose first that \(\beta>4\). If
\(\eta+q\sigma<N+1\), then
\begin{align*}
\int_{E_1}G_N(x,y)H(y)\,\dd y
&\leq
Cx_NR^{3-\eta-q\sigma}
\leq
Cx_NR^{-\sigma-1}.
\end{align*}
If \(\eta+q\sigma=N+1\), then
\begin{equation*}
\int_{E_1}G_N(x,y)H(y)\,\dd y
\leq
Cx_NR^{2-N}\log R
\leq
Cx_NR^{-\sigma-1}.
\end{equation*}
If \(\eta+q\sigma>N+1\), then
\begin{equation*}
\int_{E_1}G_N(x,y)H(y)\,\dd y
\leq
Cx_NR^{2-N}
\leq
Cx_NR^{-\sigma-1}.
\end{equation*}
Suppose next that \(\beta=4\). If \(\sigma<N-3\), then
$
\eta+q\sigma<N+1,
$
and hence
\begin{equation*}
\int_{E_1}G_N(x,y)H(y)\,\dd y
\leq
Cx_NR^{3-\eta-q\sigma}
=
Cx_NR^{-\sigma-1}.
\end{equation*}
If \(\sigma=N-3\), then
$
\eta+q\sigma=N+1.
$
By \eqref{green-inner}, we have  
\begin{equation*}
\int_{E_1}G_N(x,y)H(y)\,\dd y
\leq
Cx_NR^{2-N}\log R.
\end{equation*}

For \(y\in E_2\), one has
$
R/2\leq |y|\leq |x|+|x-y|\leq 3R/2,
$
and hence \(\langle y\rangle\simeq R\). Moreover, we also have 
$
y_N\leq x_N+|x-y|\leq CR.
$
Therefore, it follows that 
\begin{align*}
\int_{E_2}G_N(x,y)H(y)\,\dd y
&\leq
Cx_NR^{-\eta-q(\sigma+1)}
\int_{|x-y|<R/2}
y_N^{q+1}|x-y|^{2-N}\,\dd y\\
&\leq
Cx_NR^{-\eta-q(\sigma+1)}
R^{q+1}
\int_{|x-y|<R/2}|x-y|^{2-N}\,\dd y\\
&\leq
Cx_NR^{3-\eta-q\sigma}
=
Cx_NR^{3-\beta-\sigma}
\leq
Cx_NR^{-\sigma-1}.
\end{align*}

For \(y\in E_3\), since $
\langle y\rangle\simeq R$ and $
y_N\leq2R, 
$
we deduce
\begin{align*}
\int_{E_3}G_N(x,y)H(y)\,\dd y
\leq
Cx_NR^{3-\eta-q\sigma}
\leq
Cx_NR^{-\sigma-1}.
\end{align*}

Finally, if \(y\in E_4\), then
$
|x-y|\geq |y|-|x|\geq |y|/2.
$
Since  \(y_N\leq|y|\), we obtain
\begin{align*}
\int_{E_4}G_N(x,y)H(y)\,\dd y
&\leq
Cx_N
\int_{|y|>2R}
|y|^{2-N}
y_N^{q+1}
\langle y\rangle^{-\eta-q(\sigma+1)}
\,\dd y\\
&\leq
Cx_N\int_{2R}^{\infty}
r^{2-\eta-q\sigma}\,\dd r
\leq
Cx_NR^{-\sigma-1}.
\end{align*}

Consequently, if \(\beta>4\), or if \(\beta=4\) and \(\sigma<N-3\), the preceding
estimates give
\begin{equation*}
\G[H](x)
\leq
Cx_NR^{-\sigma-1}
\simeq
C\omega_\sigma(x).
\end{equation*}
This proves \eqref{Green-upper}.
If \(\beta=4\) and \(\sigma=N-3\), we have 
\begin{equation*}
\G[H](x)
\leq
Cx_NR^{2-N}\log R
\simeq
C\omega_{N-3}(x)\log(2+|x|),
\end{equation*}
which proves \eqref{Green-critical-log}.

It remains to establish the lower bound in the logarithmic case. Let
\(x\in\Gamma\) and \(|x|=R\) be sufficiently large. Restrict the
integral to
$
\Gamma\cap\{2<|y|<R/4\},
$
then 
$
|x-y|\simeq R$,
$
x_N\simeq R$,
and $
y_N\simeq |y|.
$
Since 
$
H(y)
\geq
c|y|^{-\eta-q\sigma}$, it follows by \eqref{GN-estimate} that 
\begin{align*}
\G[H](x)
&\geq
cx_NR^{2-N}
\int_2^{R/4}
r^{N-\eta-q\sigma}\,\dd r
\geq
c\omega_{N-3}(x)\log R.
\end{align*}
This proves the reverse inequality and completes the proof.
\end{proof}

\section{Nonexistence under Nonhomogeneous Navier Conditions}\label{sect5}
In this section, we establish the necessity of the parameter
conditions in Theorem~\ref{thm-forced}. Starting from the lower bound for
the linear boundary potential obtained in Section~\ref{sharp estimates}, we derive
some lower estimates for positive solutions through the
Riesz potential and the Navier Green operator. These estimates
lead to nonexistence when the condition \eqref{condition-forced-regular} or \eqref{condition-forced-saturated} fails, with
logarithmic refinements used to exclude the critical endpoint cases.

\begin{theorem}
\label{thm-forced-nonexistence}
Assume that $g$ satisfies \eqref{g-two-sided}. Then problem \eqref{Pg} admits no positive classical
solution for any $\lambda>0$ if one of the following
conditions holds:
\begin{enumerate}
 \item $m\le2$;
 \item $2<m<N-1$ and \eqref{condition-forced-regular} fails;
 \item $m\ge N-1$ and \eqref{condition-forced-saturated} fails.
\end{enumerate}
\end{theorem}
\begin{proof}
Suppose that $u$ is a positive classical solution of \eqref{Pg} for
some $\lambda>0$. 
By Proposition~\ref{prop-representation} and Lemma~\ref{lem-Bg-size}, we know that $m>1$, and
\begin{equation}\label{first-lower}
 u(x)\ge B_g(x)\ge c_0|x|^{-\delta},
 \quad x\in\Gamma,\quad |x|\ge R_0,
\end{equation}
for  $R_0>2$ sufficiently large and $\delta=\min\{m-2,N-3\}$.
Moreover, by \eqref{GN} and the mean-value theorem, we have  
\begin{equation}\label{conical-kernel-lower}
 G_N(x,y)\ge c|x|^{3-N}|y|
\end{equation}
where $x,y\in\Gamma$ and
$
 R_0<|y|\le |x|.
$

\medskip
\noindent
\textbf{Step 1.} We have 
\begin{equation}\label{necessary-p-delta}
 p\delta>N-\alpha.
\end{equation}
In particular, $\delta>0$, and therefore $m>2$. In fact, if $p\delta\le N-\alpha$,
for fixed $x^0\in\R^N_+$, it follows by \eqref{first-lower} that
\begin{equation*}
\begin{aligned}
 \I_\alpha(u^p)(x^0)
 \ge
 c\int_{\Gamma\cap\{|y|>R_0\}}
 \frac{|y|^{-p\delta}}{|x^0-y|^\alpha}\dd y
 \ge
 c\int_{R_0}^{\infty}
 r^{N-1-\alpha-p\delta}\dd r=\infty,
\end{aligned}
\end{equation*}
which is impossible.

\medskip
\noindent
\textbf{Step 2. }
We now iterate the lower bound in \eqref{first-lower}. Set
$s_0=\delta$. By Eq.~\eqref{necessary-p-delta},
$ps_0>N-\alpha$.
Let $x\in\Gamma$, $|x|=R$, and assume that $R\ge4R_0$. We denote
$
 A_R:=\Gamma\cap\{R_0<|y|<R/2\},
$
then  $|x-y|\le 3R/2$ on $A_R$. 
Hence, from \eqref{first-lower}, we obtain
\begin{equation*}
\begin{aligned}
\I_\alpha(u^p)(x)
&\ge
\int_{A_R}\frac{u(y)^p}{|x-y|^\alpha}\,\dd y
\ge
c
\begin{cases}
R^{N-\alpha-ps_0},&ps_0<N,\\[2mm]
R^{-\alpha}\log\!\left(\dfrac{R}{2R_0}\right),&ps_0=N,\\[3mm]
R^{-\alpha},&ps_0>N,
\end{cases}
\end{aligned}
\end{equation*}
for \(R\ge4R_0\), which implies that  
\begin{equation}\label{u2}
	\I_\alpha(u^p)(x)
\ge
\begin{cases}
c|x|^{N-\alpha-ps_0},&ps_0<N,\\[2mm]
c|x|^{-\alpha},&ps_0\ge N,
\end{cases}
\quad x\in\Gamma,\quad |x|\ge R_0.
\end{equation}
Let  \begin{equation*}
 s_1=
 \begin{cases}
 (p+q)s_0+\alpha-N-4,&ps_0<N,\\
 qs_0+\alpha-4,&ps_0\ge N.
 \end{cases}
\end{equation*}

We next claim that a positive classical solution of \eqref{Pg} can exist only if
$
 s_1\ge s_0.
$
Indeed, we take  \begin{equation}\label{theta-definition}
 \Theta
 :=
 \min\bigl\{
 \alpha+(q-1)\delta,\,
 \alpha-N+(p+q-1)\delta
 \bigr\},
\end{equation}
then it suffices to show that $\Theta\ge4.$
Suppose, to the contrary, that $\Theta<4$. 
Using \eqref{conical-kernel-lower} and \eqref{u2}, for $x\in\Gamma$ with $|x|=R$, we deduce that 
\begin{equation*}
\begin{aligned}
 u(x)
\ge
\lambda\int_{\R^N_+}
G_N(x,y)\I_\alpha(u^p)(y)u(y)^q\,\dd y
 \ge
 cR^{3-N}
 \int_{R_0}^{R}r^{N-4-s_1}\dd r
 \ge
 c|x|^{-s_1}.
\end{aligned}
\end{equation*}
The last estimate follows from $
 s_1<s_0=\delta\le N-3$.

The same argument can now be repeated. As long as
$ps_j>N-\alpha$, define
\begin{equation}\label{power-exponent-recurrence}
 s_{j+1}
 =
 \begin{cases}
 (p+q)s_j+\alpha-N-4,&ps_j<N,\\
 qs_j+\alpha-4,&ps_j\ge N.
 \end{cases}
\end{equation}
A directly calculation shows that
\begin{equation}\label{sj-upper}
 s_{j+1}<s_j\le\delta\le N-3.
\end{equation}
We prove inductively that there exists $c_j>0$ such that
\begin{equation}\label{power-lower-j}
 u(x)\ge c_j|x|^{-s_j},
 \quad x\in\Gamma,\quad |x|\ge R_0.
\end{equation}
The assertion holds for $j=0$ by \eqref{first-lower}. Assume that
\eqref{power-lower-j} holds for some $j$ and that $ps_j>N-\alpha$. Repeating the 
estimate in \eqref{u2}, it follows that  
\begin{equation*}
 \I_\alpha(u^p)(x)
 \ge
 \begin{cases}
 c|x|^{N-\alpha-ps_j},&ps_j<N,\\
 c|x|^{-\alpha},&ps_j\ge N,
 \end{cases}
 \quad x\in\Gamma,\quad |x|\ge R_0.
\end{equation*}
Using \eqref{conical-kernel-lower} again,  we obtain
\begin{equation*}
\begin{aligned}
 u(x)
 &\ge
 cR^{3-N}
 \int_{R_0}^{R}r^{N-4-s_{j+1}}\dd r
 \ge
 c|x|^{-s_{j+1}},
\end{aligned}
\end{equation*}
which completes the induction.

If $ps_j>N-\alpha$ holds for every $j$, then by 
\eqref{sj-upper}, there holds  
\[
s_j
\leq
\delta+j(\Theta-4)
\rightarrow-\infty,\quad\text{as} ~ j\rightarrow +\infty,
\]
which is impossible since 
$
s_j>\frac{N-\alpha}{p}>0.
$
Hence there exists a finite index $j$ such that
$
ps_j\leq N-\alpha.
$
Therefore, by \eqref{power-lower-j}, we drieve that 

\begin{equation*}
 \I_\alpha(u^p)(x^0)
 \ge
 c\int_{R_0}^{\infty}
 r^{N-1-\alpha-ps_j}\dd r
 =
 \infty,
\end{equation*}
contrary to the definition of a classical solution. Therefore, there holds 
 $\Theta\ge4$.

\textbf{Step 3. }
For the case $\Theta=4$, we consider $
p\delta=N$ or  $\delta=N-3$.
We first record the elementary estimate
\begin{equation}\label{log-integral-estimate}
\int_0^L e^{-k(L-t)}t^b\,\dd t
\geq
c\frac{L^{b+1}}{1+b+kL},
\quad k,b\geq0,\quad L>0,
\end{equation}
where $c>0$ is independent of $k$, $b$, and $L$.
Indeed, it suffices to restrict the integral to
$
L-\frac{L}{2(1+b+kL)}<t<L.
$
In particular, for $L\geq1$ and fixed $k\geq0$,
\begin{equation}\label{log-integral-estimate-large}
\int_0^L e^{-k(L-t)}t^b\,\dd t
\geq
\frac{c_k}{1+b}L^b.
\end{equation}
We now prove by induction that there exist sequences
$\{a_j\}_{j\ge0}\subset[0,\infty)$ and
$\{c_j\}_{j\ge0}\subset(0,\infty)$ such that
\begin{equation}\label{iterated-log-lower}
 u(x)\ge
 c_j|x|^{-\delta}
 \left(\log\frac{|x|}{R_0}\right)^{a_j},
 \quad
 x\in\Gamma,\quad |x|>R_0,
\end{equation}
for every $j\ge0$.
By \eqref{first-lower}, \eqref{iterated-log-lower} holds with $a_0=0$.
Assume that \eqref{iterated-log-lower} holds for some $j>0$.
Set
$
L=\log\frac{|y|}{R_0}.
$
and 
$r=R_0e^t$, using\eqref{log-integral-estimate}, and
integrating  over  $R_0<r<|y|$, we have  
\[
\I_\alpha(u^p)(y)
\geq
\begin{cases}
\displaystyle
\frac{Cc_j^p}{1+a_j}
|y|^{N-\alpha-p\delta}
\left(\log\frac{|y|}{R_0}\right)^{pa_j},
&p\delta<N,\\[4mm]
\displaystyle
\frac{Cc_j^p}{1+a_j}
|y|^{-\alpha}
\left(\log\frac{|y|}{R_0}\right)^{pa_j+1},
&p\delta=N,\\[4mm]
\displaystyle
C_0|y|^{-\alpha},
&p\delta>N,
\end{cases}
\]
for every $y\in\Gamma$ satisfying $|y|\geq eR_0$. The constants are independent of $j$.
Thus, we conclude that 
\begin{equation}\label{uin}
 u(x)\ge
 \widetilde c_{j+1}|x|^{-\delta}
 \left(\log\frac{|x|}{R_0}\right)^{a_{j+1}},
 \quad
 x\in\Gamma,\quad |x|\ge eR_0,
\end{equation}
where
\begin{equation*}
 \widetilde c_{j+1}=
 \begin{cases}
  \displaystyle
  \frac{C\lambda c_j^{p+q}}{(1+a_j)^2},
  &p\delta\le N,\\[4mm]
  \displaystyle
  \frac{C\lambda c_j^q}{1+a_j},
  &p\delta>N,
 \end{cases}
\end{equation*}
 and 
 \begin{equation}\label{aj}
	a_{j+1}=
 \begin{cases}
  (p+q)a_j+1,
  &p\delta=N,\quad \delta<N-3,\\
  (p+q)a_j+1,
  &p\delta<N,\quad \delta=N-3,\\
  (p+q)a_j+2,
  &p\delta=N,\quad \delta=N-3,\\
  qa_j+1,
  &p\delta>N,\quad \delta=N-3.
 \end{cases}
 \end{equation}
Here $C>0$ is independent of $j$. In fact, when $p\delta<N$ and $\delta=N-3$, setting 
$
k=N-p\delta>0$, 
$
L=\log\frac{|x|}{R_0}$, and using 
\eqref{log-integral-estimate} again, we obtain \eqref{uin}.
For $R_0<|x|\le eR_0$, set
\begin{equation}\nonumber
m_0=
\min\limits_{{x\in\overline{\Gamma},~ R_0\le |x|\le eR_0}}
u(x)|x|^\delta>0.	
\end{equation}
Taking  $c_{j+1}
 =
 \min\{1,m_0,\widetilde c_{j+1}\}$, then 
\eqref{iterated-log-lower} holds for  $j+1$, 
This completes the induction.

In each of the four cases in \eqref{aj}, there exist
constants $\gamma>1$ and $\beta\geq1$ such that
\[
a_{j+1}=\gamma a_j+\beta,
\quad
a_0=0,
\]
and hence 
$
a_j
=
\beta\frac{\gamma^j-1}{\gamma-1}.
$
Consequently, there exist constants $A_*,A^*>0$ such that
\begin{equation}\label{aj-geometric}
A_*\gamma^j
\leq
a_j
\leq
A^*\gamma^j
\end{equation}
for all sufficiently large $j$. In particular,
\[
\log(1+a_j)\leq C(j+1).
\]
Take 
$
d_j=-\log c_j\geq0.
$
By the estimates for $\widetilde c_{j+1}$, we have
\[
-\log\widetilde c_{j+1}
\leq
\gamma d_j
+C\log(1+a_j)
+C,
\]
where $C>0$ is independent of $j$. It follows that
\[
d_{j+1}
\leq
\gamma d_j+C(j+1),
\]
from which we can conclude that
\[
\begin{aligned}
d_j
&\leq
\gamma^jd_0
+
C\sum_{\ell=0}^{j-1}
\gamma^{j-1-\ell}(\ell+1)
\leq
C_*\gamma^j
\end{aligned}
\]
for some constant $C_*>0$. Hence
\begin{equation}\label{cj-geometric}
c_j\geq\exp(-C_*\gamma^j).
\end{equation}

We now choose a fixed \(x\in\Gamma\), independent of \(j\), such that
$
A_*\log\left(\log\frac{|x|}{R_0}\right)>C_*.
$
Using \eqref{iterated-log-lower},
\eqref{aj-geometric}, and \eqref{cj-geometric}, we obtain
\begin{equation*}
\begin{aligned}
u(x)
&\ge
|x|^{-\delta}
\exp\left[
-C_*\gamma^j
+a_j\log\left(\log\frac{|x|}{R_0}\right)
\right]\\
&\ge
|x|^{-\delta}
\exp\left\{
\gamma^j
\left[
-C_*+
A_*\log\left(\log\frac{|x|}{R_0}\right)
\right]
\right\}\rightarrow\infty, \quad \text{as}~ j\rightarrow +\infty,
\end{aligned}
\end{equation*}
which is impossible. Therefore, 
when $\Theta=4$, no positive classical
solution of \eqref{Pg} exists if  $p\delta=N$ or  $\delta=N-3$.

\textbf{Step 4.}
Suppose that $2<m<N-1$, then $\delta=m-2<N-3$. By \eqref{theta-definition}, $\Theta\geq4$ 
 is equivalent to 
\begin{equation*}
 q\ge1+\frac{4-\alpha}{m-2},
 \quad
 p+q\ge1+\frac{N+4-\alpha}{m-2}.
\end{equation*}
Moreover, if 
\begin{equation*}
 (p,q)
 =
 \left(
 \frac{N}{m-2},
 1+\frac{4-\alpha}{m-2}
 \right),
\end{equation*}
one has $\Theta=4$ and $p\delta=N$. Based on the above analysis, we conclude
\eqref{condition-forced-regular} is necessary for the existence of positive  classical solutions to \eqref{Pg}.

Similarly, suppose that $m\ge N-1$. Then $\delta=N-3$. Note that \eqref{condition-forced-saturated} is necessary for the existence of positive  classical solutions to \eqref{Pg}. This
completes the proof.
\end{proof}
\section{Construction of solutions for small coupling}\label{sect6}
We now prove the sufficiency of the parameter conditions
in Theorem~\ref{thm-forced}. Using the potential estimates established in Section~\ref{sharp estimates}, we construct a weighted upper bound that
is preserved by the nonlinear Green operator. A monotone
iteration argument then yields a positive solution to \eqref{Pg} for
sufficiently small $\lambda>0$.

\begin{theorem}
\label{thm-forced-existence}
Assume $g$ satisfies \eqref{g-two-sided}.  Suppose that either
\begin{enumerate}
 \item $2<m<N-1$ and \eqref{condition-forced-regular} holds; or
 \item $m\ge N-1$ and \eqref{condition-forced-saturated} holds.
\end{enumerate}
Then there exists $\lambda_0=\lambda_0(N,\alpha,p,q,g)>0$ such that
\eqref{Pg} has a positive classical solution for every
$0<\lambda\le\lambda_0$.
\end{theorem}
We prove Theorem~\ref{thm-forced-existence} by monotone iteration.  We
first construct a weighted order interval that is invariant under the
nonlinear Green operator.  Starting from the linear boundary potential,
we then obtain an integral solution and recover its Navier traces and
classical regularity.
Let
\begin{equation*}
 \mathcal T(w)(x)=\int_{\R^N_+}G_N(x,y)
 \I_\alpha(w^p)(y)w(y)^q\dd y.
\end{equation*}
This operator is positive and order preserving.

\begin{lemma}\label{lem-invariant}
Assume one of the alternatives in
Theorem~\ref{thm-forced-existence}. Then there exist
$\sigma\in(0,\delta]$, $M>0$, and $C_*>0$ such that the
function
$
 W=M\omega_\sigma
$
satisfies
\begin{equation}\label{bgtw}
B_g\le W,
 \quad
 \mathcal T(W)\le C_*W
 \quad\text{in }\R^N_+.	
\end{equation}
 
\end{lemma}

\begin{proof}
For  the two cases in Theorem~\ref{thm-forced-existence}, there holds
$
 p\delta>N-\alpha.
$
Set
$
 \eta_\delta=\alpha-\max\{0,N-p\delta\}$, then 
 $
 \Theta=\eta_\delta+(q-1)\delta.
$
Moreover, by \eqref{condition-forced-regular}, we have  $\Theta\ge4$, whereas
by \eqref{condition-forced-saturated}, we have  $\Theta>4$.

Assume first that $\Theta=4$.  This case can occur only when
$2<m<N-1$.  Hence $\delta=m-2<N-3$, and it follows from \eqref{condition-forced-regular}  that $p\delta\ne N$.
By Lemma~\ref{lem-Bg-size}, we choose $M>0$ so large that
$
 B_g\le M\omega_\delta
$ in $\R^N_+$,
and set $W=M\omega_\delta$.  Using Lemma~\ref{lem-riesz-weight} and
Lemma~\ref{lem-weighted-kernels}, we  yield
\begin{equation*}
 \I_\alpha(W^p)(x)
 \le C M^p\langle x\rangle^{-\eta_\delta},\quad  x\in \R^N_+,
\end{equation*}
and
\begin{equation*}
 \mathcal T(W)(x)
 \le C M^{p+q}\omega_\delta(x)
 \le C_*W(x), \quad  x\in \R^N_+.
\end{equation*}

Assume next that $\Theta>4$.  We may choose
$k\in(0,\delta)$ sufficiently close to $\delta$ so that
\begin{equation*}
 pk>N-\alpha,
 \quad
 \eta_k+(q-1)k>4,
 \quad
 pk\ne N,
\end{equation*}
where
\begin{equation*}
 \eta_k=\alpha-\max\{0,N-pk\}.
\end{equation*}
Thus, by   Lemma~\ref{lem-Bg-size}, we have  
\begin{equation*}
 B_g\le M\omega_k\quad\text{in }\R^N_+,
\end{equation*}
for $M$ sufficiently large. Here we have used the fact that $\log(2 + |x|) \leq C\langle x\rangle ^{\delta-k}$ when $m=N-1$. With $W=M\omega_k$,
from Lemma~\ref{lem-riesz-weight} and Lemma~\ref{lem-weighted-kernels}, we obtain  
\begin{equation*}
 \mathcal T(W)(x)
 \le C M^{p+q}\omega_k(x)
 \le C_*W(x),  \quad  x\in \R^N_+.
\end{equation*}
Thus \eqref{bgtw} holds in both cases.
\end{proof}

\begin{proof}[Proof of Theorem~\ref{thm-forced-existence}]

\smallskip
 Fix $A>1$ and
set
$
 \lambda_0=\frac{A-1}{C_*A^{p+q}}.
$
For $0<\lambda\le\lambda_0$, define
\begin{equation}\label{iteration}
 u_0=B_g,
 \quad
 u_{n+1}=B_g+\lambda\mathcal T(u_n),
 \quad n\ge0.
\end{equation}
Since $\mathcal T$ is order preserving, we have
\begin{equation*}
 u_0\le u_1\le\cdots\le u_n\le u_{n+1}.
\end{equation*}
By the homogeneity of $\mathcal T$ and \eqref{bgtw}, it follows that  
\begin{equation*}
 B_g+\lambda\mathcal T(AW)
 \le
 \bigl(1+\lambda C_*A^{p+q}\bigr)W
 \le AW\quad \text{in}~\R_{+}^N.
\end{equation*}
Since $u_0=B_g\le W\le AW$ in $\R_{+}^N$, using \eqref{iteration}, we  yield
\begin{equation*}
 B_g\le u_n\le AW
 \quad\text{in }\R^N_+,\quad n\ge0.
\end{equation*}
Thus, there exists a  finite function $u$ satisfying
\begin{equation}\label{aw1}
	B_g\le u\le AW \quad\text{in }\R^N_+
\end{equation} such that $u_n\rightarrow u$, as $n\rightarrow+\infty$.

For every $y\in\R^N_+$, we obtain from the monotone convergence theorem that 
\begin{equation*}
 \I_\alpha(u_n^p)(y)u_n(y)^q
\rightarrow
 \I_\alpha(u^p)(y)u(y)^q, \quad\text{as} ~n\rightarrow+\infty.
\end{equation*}
Applying the monotone convergence theorem again, together with 
\eqref{iteration}, we have 
\begin{equation}\label{existence-integral-equation}
 u(x)=B_g(x)+\lambda\int_{\R^N_+}G_N(x,y)
 \I_\alpha(u^p)(y)u(y)^q\dd y\quad \text{in}~\R_{+}^N.
\end{equation}
Moreover, by Lemma~\ref{lem-riesz-weight}, we get 
\begin{equation}\label{AW}
\I_\alpha(u^p)
 \le A^p\I_\alpha(W^p)<\infty
 \quad\text{in }\R^N_+.	
\end{equation}

\smallskip
Next we show that $u$ satisfies \eqref{Pg} in the distributional sense.
Set
\begin{equation*}
 F=\lambda\I_\alpha(u^p)u^q.
\end{equation*}
We obtain from \eqref{aw1} and \eqref{AW} that  
$F\in L^\infty_{\rm loc}(\overline{\R^N_+})$. For $x\in \R^N_+$, define
\begin{equation}\label{e5}
 v(x)=P[g](x)+\int_{\R^N_+}G_2(x,y)F(y)\dd y.
\end{equation}
Moreover, $v$ is finite and locally bounded in $\R^N_+$.  Indeed,  fix $x^0\in\R^N_+$.  For every compact $K\subset\overline{\R^N_+}$, there exist $R>0$ and
$C_K>0$ such that
\begin{equation}\label{g2}
	G_2(x,y)\le C_KG_N(x^0,y),
 \quad x\in K,\quad |y|\ge R.
\end{equation}

On the other hand, it follows from \eqref{e5} that 
\begin{equation*}
 \int_{\R^N_+}G_N(x^0,y)F(y)\dd y
 =u(x^0)-B_g(x^0)<\infty.
\end{equation*}
Therefore, $v$ is well-defined.

Notice that $-\Delta_xG_2(x,y)=\delta_y$ in $\R^N_+$, using \eqref{Bg-Pg}, \eqref{GN-G2}, and Tonelli's theorem, we have
 $$-\Delta u=v,
 \quad
 -\Delta v=F
 \quad\text{in }\mathcal D'(\R^N_+).
$$

It remains to prove that $u$ satisfies the Navier boundary condition in \eqref{Pg}. Fix a compact set $K\Subset\R^{N-1}$ and write
$x=(x',t)$ with $x'\in K$ and $t>0$. 
 Choose $r_0>0$ and denote three regions by 
\begin{equation*}
 D_1(x)=\{|x-y|<2t\},
 \quad
 D_2(x)=\{2t\le |x-y|<r_0\},
 \quad
 D_3(x)=\{|x-y|\ge r_0\}.
\end{equation*}
Since $F$ is locally bounded, we have 
\begin{equation*}
 \int_{D_1(x)}G_2(x,y)F(y)\dd y
 \le C\int_0^{2t}\rho^{2-N}\rho^{N-1}\dd\rho
 \le Ct^2.
\end{equation*}
On $D_2(x)$, since $y_N\le t+|x-y|\le 3|x-y|/2$, we obtain 
\begin{equation*}
 \int_{D_2(x)}G_2(x,y)F(y)\dd y
 \le Ct\int_{2t}^{r_0}\dd\rho
 \le Ct.
\end{equation*}
On $D_3(x)$,
Fix $L>0$ sufficiently large and write
\begin{equation*}
 \int_{D_3(x)}G_2(x,y)F(y)\,\dd y
 =
 \int_{D_3(x)\cap B_L}G_2(x,y)F(y)\,\dd y
 +
 \int_{D_3(x)\setminus B_L}G_2(x,y)F(y)\,\dd y.
\end{equation*}
We know that the integration over $D_3(x)\cap B_L$ is finte.
Moreover, for every fixed $y\in\R^N_+$,
\begin{equation*}
 G_2((x',t),y)\rightarrow0
 \quad\text{as }t\rightarrow0.
\end{equation*}
Hence by the dominated convergence theorem, we yield
\begin{equation*}
 \int_{D_3(x)\cap B_L}G_2(x,y)F(y)\,\dd y
 \rightarrow0
 \quad\text{as }t\rightarrow0.
\end{equation*}
For the remaining integral,  it follows from \eqref{g2} that 
\begin{equation*}
 \sup_{\substack{x'\in K\\0<t<t_0}}
 \int_{D_3(x)\setminus B_L}G_2(x,y)F(y)\,\dd y
 \le
 C_K\int_{\R^N_+\setminus B_L}G_N(x^0,y)F(y)\,\dd y\rightarrow0,\quad\text{as }L\to\infty.
\end{equation*}
Consequently, combining the  integration  above $D_{i}(x)$ $ (i=1,2,3)$ and  taking $L\to\infty$,  we have 
\begin{equation}\label{g22}
\int_{\R^N_+}G_2(x,y)F(y)\,\dd y
 \rightarrow0\ \ \text{as }t\rightarrow0
\end{equation}
locally uniformly with respect to $x'\in\R^{N-1}$.

We also verify the boundary trace of $u$. By
\eqref{aw1} and the definition
$W=M\omega_\sigma$, we have
\[
0\leq u(x)
\leq
AMx_N\langle x\rangle^{-\sigma-1}
\leq
AMx_N
\quad\text{in }\R^N_+.
\]
Hence, for every compact set $K\Subset\R^{N-1}$,
\[
\sup_{x'\in K}u(x',t)
\leq
AMt
\rightarrow0
\quad\text{as }t\rightarrow0.
\]
Therefore,
\[
u=0
\quad\text{on }\partial\R^N_+
\]
in the locally uniform sense.
By the definition of $P[g]$ and
$g$ is continuous, we deduce that 
\begin{equation*}
 \lim_{t\rightarrow0}P[g](x',t)=g(x')
\end{equation*}
locally uniformly for each $x'\in\R^{N-1}$. Together with \eqref{g22}, we yield
\begin{equation*}
 \lim_{t\rightarrow0}v(x',t)=g(x')
\end{equation*}
locally uniformly in $x'$. Therefore, 
we conclude that
\begin{equation*}
 u=0,
 \quad
 v=g
 \quad\text{on }\partial\R^N_+.
\end{equation*}

 Notice that 
\begin{equation*}
\begin{cases}
 -\Delta v=F & \text{in }\R^N_+,\\
 v=g & \text{on }\partial\R^N_+,
\end{cases}
\quad
\begin{cases}
 -\Delta u=v & \text{in }\R^N_+,\\
 u=0 & \text{on }\partial\R^N_+.
\end{cases}
\end{equation*}
Since both $F$ and $v$ are locally bounded on
$\overline{\R^N_+}$, by the interior and boundary $W^{2,r}$ estimates
\cite[Chapter~9]{GilbargTrudinger}, it follows that 
$
 u,v\in W^{2,r}_{\rm loc}(\overline{\R^N_+}), 
$ for any $r>N$.
Moreover, by the Sobolev embedding theorem, 
$
 u,v\in C^{1,\gamma}_{\rm loc}(\overline{\R^N_+})$ with 
 $
 \gamma=1-\frac Nr.
$
In particular, $v\in C^{0,\gamma}_{\rm loc}
(\overline{\R^N_+})$. Using the boundary Schauder estimates
 \cite[Chapter~6]{GilbargTrudinger}, we know that  $
 u\in C^{2,\gamma}_{\rm loc}(\overline{\R^N_+}).
$

It remains to establish the interior fourth-order regularity.
Fix
$
K_0\Subset\overline{\R^N_+}
$
and choose $R>1$ sufficiently large that
$K_0\subset B_{R/2}$. Let $x,z\in K_0$ and set
$
r_0=|x-z|<1.
$
We split $\R^N_+$ into
$
 B_{2r_0}(x)\cup B_{2r_0}(z)
$
and its complement.
Since $u$ is locally bounded and $\alpha<N$, we have 
\[
\int_{B_{2r_0}(x)\cup B_{2r_0}(z)}
u(y)^p
\left(
\frac1{|x-y|^\alpha}
+
\frac1{|z-y|^\alpha}
\right)\dd y
\leq
C_{K_0}r_0^{N-\alpha}.
\]
For $y\in \left(B_{R}\cap\mathbb{R}^{N}_{+}\right)\setminus \left\{B_{2r_0}(x)\cup B_{2r_0}(z)\right\}$, 
using the mean-value theorem,  we obtain 
\[
\left|
\frac1{|x-y|^\alpha}
-
\frac1{|z-y|^\alpha}
\right|
\leq
C_{K_0}r_0
\left(
|x-y|^{-\alpha-1}
+
|z-y|^{-\alpha-1}
\right),
\]
from which it follows that 
\[
\int_{\left(B_{R}\cap\mathbb{R}^{N}_{+}\right)\setminus \left\{B_{2r_0}(x)\cup B_{2r_0}(z)\right\}}
u(y)^p
\left(
\frac1{|x-y|^\alpha}
+
\frac1{|z-y|^\alpha}
\right)\dd y
\leq C_{K_0}r_0
\int_{2r_0}^{2R}r^{N-\alpha-2}\,\dd r.
\]
Finally, for $|y|\geq R$, we have
\[
\left|
\frac1{|x-y|^\alpha}
-
\frac1{|z-y|^\alpha}
\right|
\leq
C_{K_0}r_0|y|^{-\alpha-1}.
\]
since $u\le AW$ in $\R^N_+$ and using
Lemma~\ref{lem-riesz-weight}, we obtain that 
\[
\begin{aligned}
&\int_{\R^N_+\setminus B_R}
u(y)^p
\left|
\frac1{|x-y|^\alpha}
-
\frac1{|z-y|^\alpha}
\right|\dd y
\leq
C_{K_0}r_0
\int_R^\infty
r^{N-\alpha-p\sigma-2}\,\dd r
\leq
C_{K_0}r_0.
\end{aligned}
\]
Combining the three estimates, we conclude that 
\[
\left|
\I_\alpha(u^p)(x)-\I_\alpha(u^p)(z)
\right|
\leq
C_{K_0}
\left(
r_0^{N-\alpha}
+
r_0\int_{2r_0}^{2R}
r^{N-\alpha-2}\,\dd r
+
r_0
\right),
\]
which implies that
\[
\left|
\I_\alpha(u^p)(x)-\I_\alpha(u^p)(z)
\right|
\leq
C_{K_0}|x-z|^\beta
\]
for every
$
0<\beta<\min\{1,N-\alpha\}.
$
 Therefore,
$
 \I_\alpha(u^p)
 \in C^{0,\beta}_{\rm loc}(\overline{\R^N_+}).
$
Since $u\in C^{1,\gamma}_{\rm loc}
(\overline{\R^N_+})$ and $q>1$, it follows that
$
 F=\lambda\I_\alpha(u^p)u^q
 \in C^{0,\theta}_{\rm loc}(\R^N_+)
$
for every
$
 0<\theta<\min\{\beta,\gamma\}.
$
Applying the Schauder estimates again, 
we obtain
\begin{equation*}
 v\in C^{2,\theta}_{\rm loc}(\R^N_+),
 \quad
 u\in C^{4,\theta}_{\rm loc}(\R^N_+).
\end{equation*}
Consequently,
\begin{equation*}
 u\in C^4(\R^N_+)
 \cap C^2_{\rm loc}(\overline{\R^N_+}).
\end{equation*}

Finally, since $g>0$ in $\partial\R^N_+$, we have 
\begin{equation*}
 P[g]>0,\quad B_g>0
 \quad\text{in }\R^N_+.
\end{equation*}
Therefore, by \eqref{existence-integral-equation} and the
representation of $v$, we know that 
\begin{equation*}
 u\ge B_g>0,
 \quad
 v=P[g]+G_2[F]>0
 \quad\text{in }\R^N_+,
\end{equation*}
which implies that  $u$ is a positive classical solution of
\eqref{Pg} in the sense of
Definition~\ref{def-classical}.
\end{proof}

Combining Theorem~\ref{thm-forced-nonexistence} and
Theorem~\ref{thm-forced-existence}, we  prove
Theorem~\ref{thm-forced}.  
The two bounds in \eqref{g-two-sided} have different roles.
The lower bound yields a conical lower estimate for $B_g$, which
is used in  the iteration in the nonexistence proof. The upper bound allows us to dominate $B_g$ by a comparison function used in the existence proof.

\appendix
\section{Figures}\label{app}
\setcounter{figure}{0}
\renewcommand{\thefigure}{\thesection.\arabic{figure}}
\renewcommand{\theHfigure}{appendix.\thesection.\arabic{figure}}

We illustrate the two alternatives in Theorem~\ref{thm-forced}.
Suppose that $N\ge5$, $0<\alpha<N$, and $g$ satisfies \eqref{g-two-sided}.
If $m\le2$, there is no positive classical solution for any $\lambda>0$.
\begin{figure}[htbp]
	\centering
		\includegraphics[width=\linewidth]{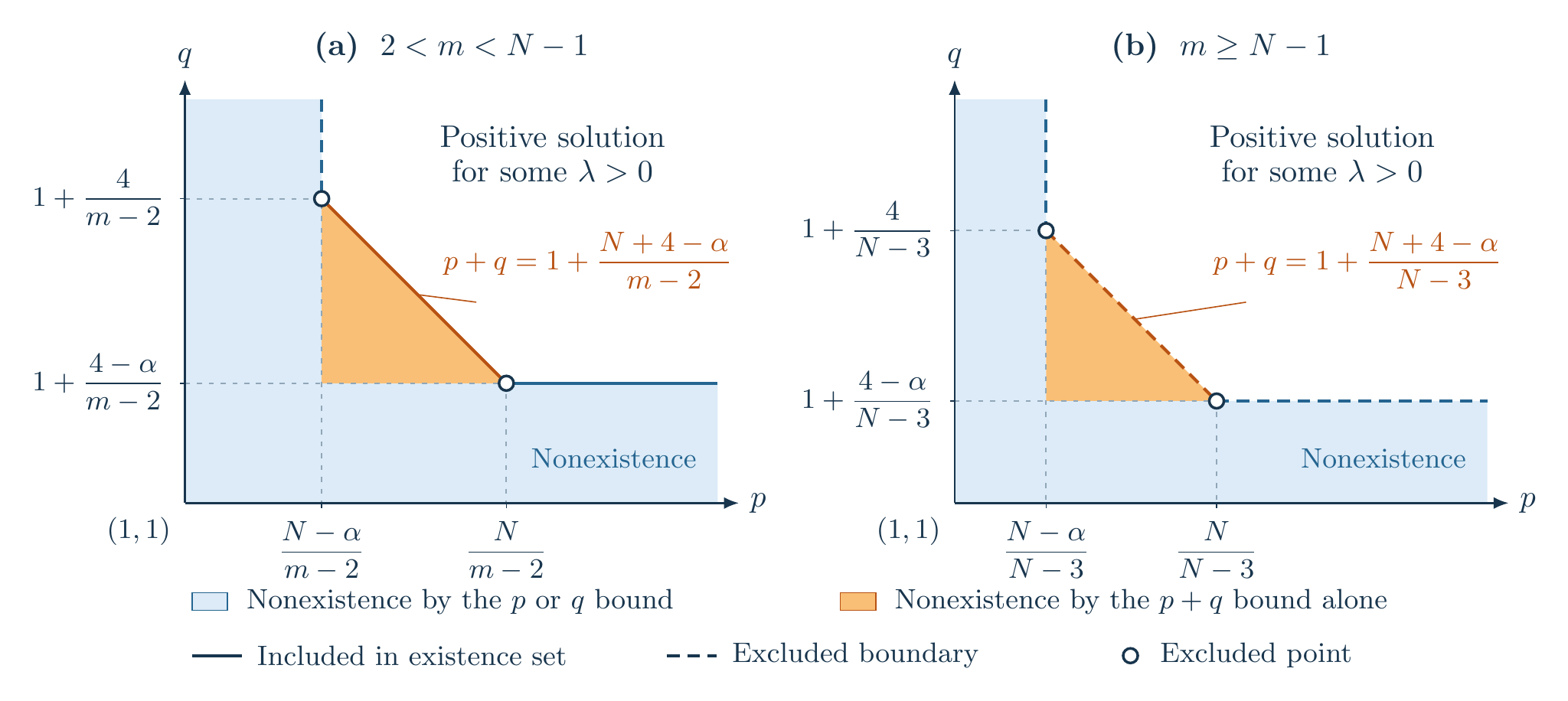}
	\caption{ $N\geq5$ and $0<\alpha<3$.}
\end{figure}
\clearpage
For $3<\alpha<N$, we illustrate the following cases.
\begin{figure}[htbp]
	\centering
	\includegraphics[page=1,width=\linewidth]{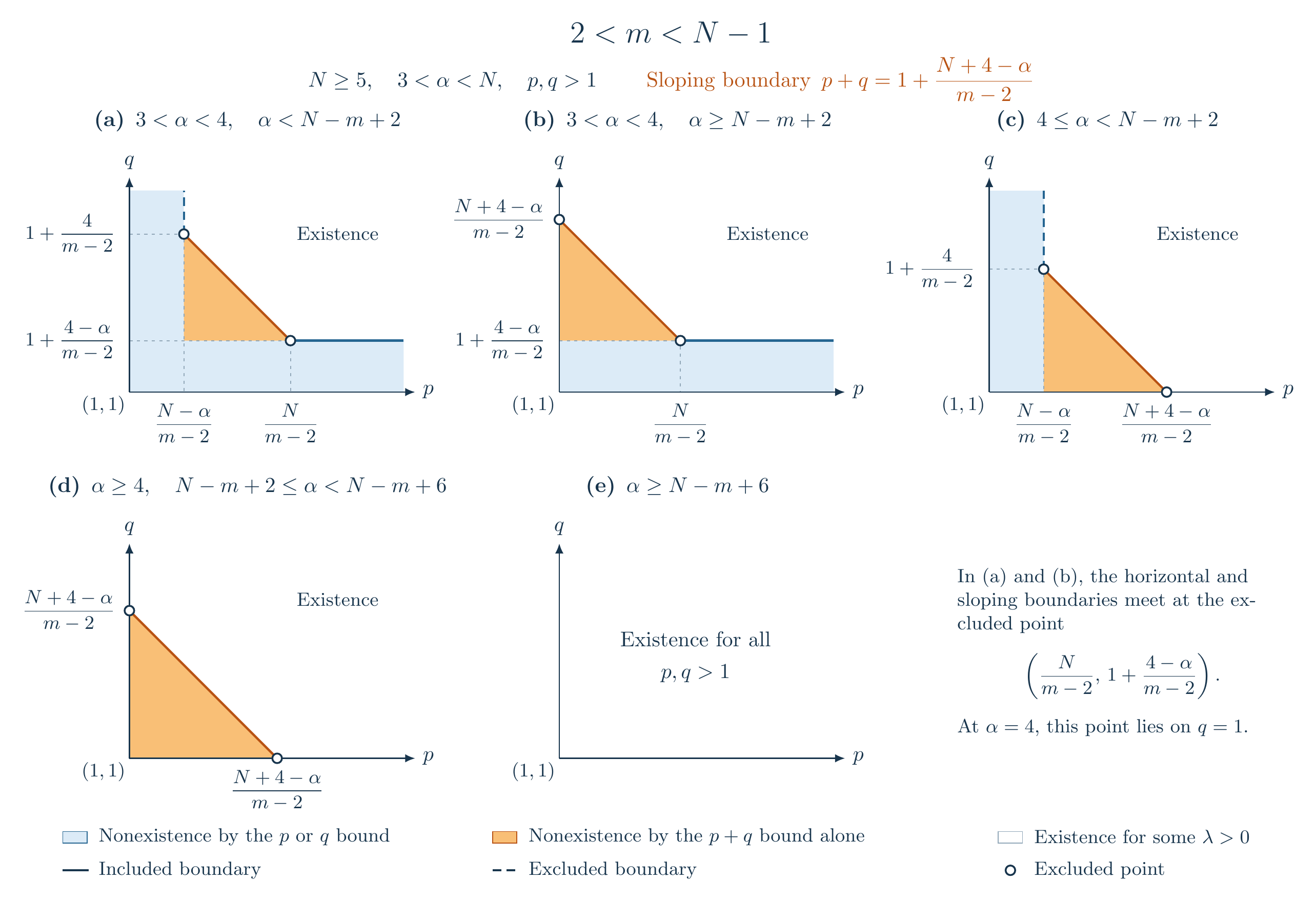}
	\caption{$2<m<N-1$ and $3<\alpha<N$.}
\end{figure}

\begin{figure}[htbp]
	\centering
	\includegraphics[page=2,width=\linewidth]{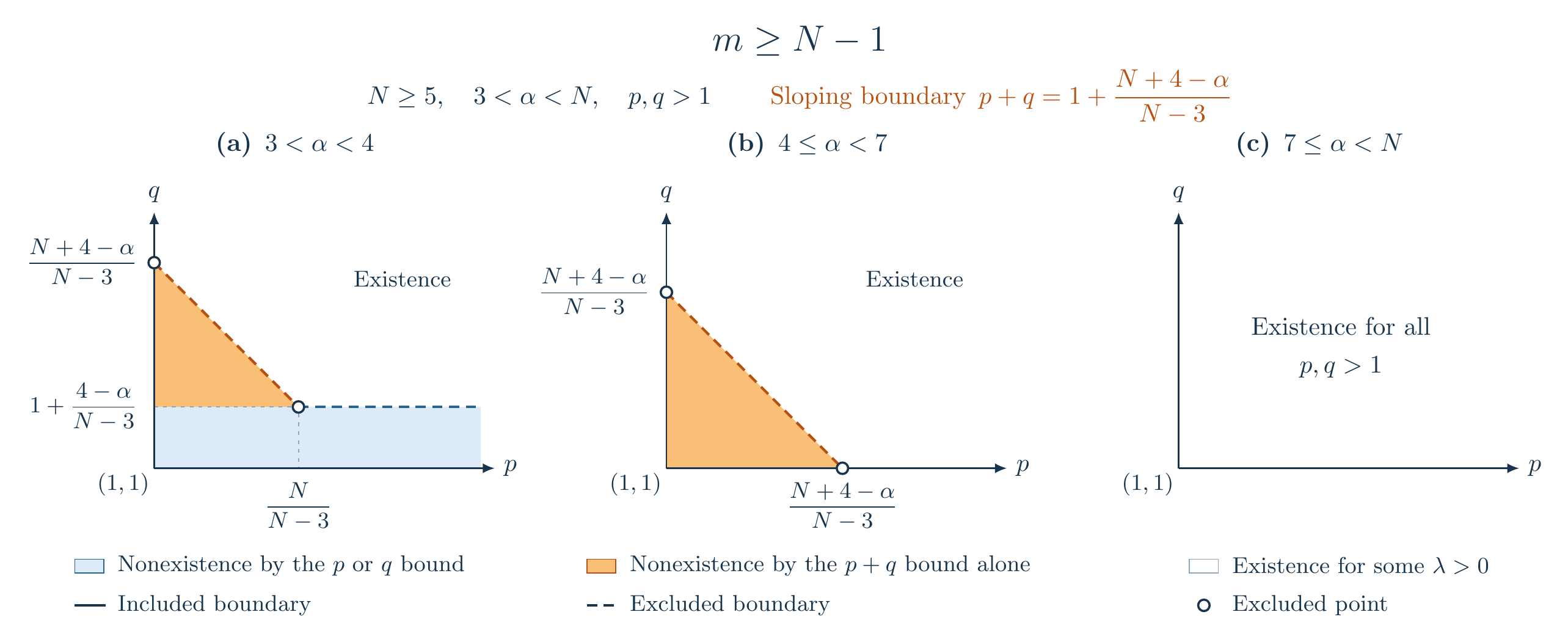}
	\caption{$m\ge N-1$ and $3<\alpha<N$.}
\end{figure}
\clearpage

\textbf{Data availability statement.} No datasets were generated or analyzed in this study.

\textbf{Declaration on the use of AI tools.} The authors used ChatGPT to assist in exploring research ideas and possible proof strategies, and to improve the language of the Introduction. All mathematical arguments and proofs were carefully checked and verified by the authors. The manuscript was written and finalized by the authors, who take full responsibility for its content.

\end{document}